\documentclass[12pt,a4paper]{article}
\usepackage{amsmath}
\usepackage{amssymb}
\usepackage{accents}
\usepackage[hidelinks]{hyperref}
\usepackage{mathtools}
\usepackage{amsthm}
\usepackage[usenames]{color}

\usepackage{graphicx}

\newcommand{\1}[1]{{\mathbf 1}{\{#1\}}}

\newcommand{\eps}{\varepsilon}
\newcommand{\Z}{{\mathbb Z}}

\newcommand{\B}{{\mathsf B}}

\newcommand{\V}{{\mathcal V}}

\newcommand{\R}{{\mathbb R}}

\newcommand{\DD}{{\mathcal D}}
\newcommand{\BB}{{\mathcal B}}
\newcommand{\T}{{\mathcal T}}

\newcommand{\EE}{{\mathcal E}}
\newcommand{\F}{{\mathcal F}}

\let\phi=\varphi
\newcommand{\A}{{\mathcal A}}

\newcommand{\hpsi}{{\widehat\psi}}

\newcommand{\diam}{{\mathop{\mathrm{diam}}}}

\newcommand{\hL}{\widehat{L}}

\newcommand{\IP}{{\mathbb P}}
\newcommand{\IE}{{\mathbb E}}

\DeclareMathSymbol{\widehatsym}{\mathord}{largesymbols}{"62}

\newcommand{\tZ}{\widetilde{Z}}

\newcommand{\hm}{\mathop{\mathrm{hm}}\nolimits}

\newcommand{\ttL}{{\widetilde L}}
\newcommand{\tH}{{\widetilde H}}

\allowdisplaybreaks

\newtheorem{theo}{Theorem}[section]
\newtheorem{lem}[theo]{Lemma}
\newtheorem{df}[theo]{Definition}
\newtheorem{prop}[theo]{Proposition}
\newtheorem{cor}[theo]{Corollary}
\newtheorem{rem}[theo]{Remark}

\newcommand{\hk}{\widehat{k}}
\newcommand{\gf}{{\mathfrak g}}

\title{Deviation probabilities for global
events in two dimensions (II): random walk on the torus
}
\author{Orph\'ee Collin$^{1}$ \and
 Serguei~Popov$^{2}$}

\begin{document}

\maketitle

{\footnotesize
\noindent $^{~1}$Technische Universit\"at Wien, Austria
\\
\noindent e-mail:
\texttt{orphee.collin@tuwien.ac.at}

\noindent $^{~2}$Centro de Matem\'atica, University of
Porto, Porto, Portugal\\
\noindent e-mail: \texttt{serguei.popov@fc.up.pt}

}

\begin{abstract}
For the local times of the simple random walk on the two-dimensional
torus up to a fixed time, we study deviation probabilities for monotone
\emph{global events} (events which, if they occur on a set, occur on all
its subsets), such as ``the torus is covered''.
We bound these deviation probabilities in terms of the typical behaviour
of independent excursions on smaller disks, decoupling the excursions in
different disks by means of soft local times.
The probability of atypical failure of such an event is essentially
the same as for independent excursions, treated in Part~I.
For atypical occurrence, the torus is different: since the time is
fixed, the total number of excursions on any given scale is very well
concentrated, and changing it is expensive. For the cover time, we obtain
moderate-deviation asymptotics and quantitative lower-tail bounds at every
fixed positive multiple of the second-order scale; for the absence of
covered disks of a given radius, we identify a regime where the power
of~$n$ in the decay exponent does not depend on the time.
\\[.3cm]\textbf{Keywords:} simple random walk, cover time,
global collections of events, soft local time, excursions
\\[.3cm]\textbf{AMS 2020 subject classifications:}
Primary 60G50; secondary 60F10, 60J10, 60J55
\end{abstract}

\section{Introduction and main results}
\label{s_intro}
Global events are properties of the field of local times which are
inherited by subsets: if such an event occurs on a set, then it also
occurs on all its subsets (for instance, ``all the sites of the set are
visited'', or ``the set contains no covered disk of radius~$b$'');
the precise definition is recalled below.
This paper is a sequel to~\cite{CP1}, where the deviation
probabilities for global events were studied in the setting of
independent excursions of the two-dimensional simple random walk
between the boundaries of two concentric disks.
Here, we consider the simple random walk on the torus
$\Z^2_n:=\Z^2/n\Z^2$ up to a fixed time. As observed in~\cite{CP1},
these two settings are not equivalent: for the random walk,
if we force it to visit a certain region more often, then it must
necessarily visit the rest of the torus less often.
For independent excursions between~$\B(n)$ and~$\partial\B(en)$,
there is no such constraint: only the number of these excursions
is fixed, but not the numbers of excursions on smaller scales
inside~$\B(n)$. For example, if each of them returns
to~$\B(n)$ (on average) a bit more often than usual before
reaching~$\partial\B(en)$, then the excursion counts increase on all
the smaller scales simultaneously, and this only has a ``Gaussian''
cost (cf.\ the proof of the lower bound in Theorem~1.1 of~\cite{CP1}).
A manifestation of this fact is the main result of~\cite{CGPV13}:
for $\gamma\in(0,1)$, the cover time~$\T_n$ of~$\Z^2_n$ satisfies
\begin{equation}
\label{eq_CGPV13}
  \IP\big[\T_n \le \tfrac{4}{\pi}\,\gamma\,n^2\ln^2 n\big]
  = \exp\big(-n^{2(1-\sqrt{\gamma})+o(1)}\big),
\end{equation}
while, with $2\gamma\ln^2 n$ independent excursions
(which is what the walk typically produces by that time
around a disk of linear size), the probability of covering
the corresponding disk is at least $\exp\big(-C\ln^2 n\big)$.
In this paper, we obtain estimates of this kind for general monotone
global events on the whole torus, and also on finer time scales.
In particular, for the cover time we show that, if $H=H_n$ is such that
$H/\ln\ln n\to\infty$ and $H/\ln n\to 0$, then
\begin{equation}
\label{eq_intro_MD}
 \IP\Big[\T_n\leq \tfrac{4}{\pi}n^2\ln^2 n
  -\tfrac{2}{\pi}n^2\ln n\,(\ln\ln n+H)\Big]
  = \exp\big(-e^{(1+o(1))H/2}\big),
\end{equation}
see Corollary~\ref{c_CT_LD}, which also covers larger values of~$H$
and, in particular, contains~\eqref{eq_CGPV13}.
Recall that, by~\cite{A21}, the cover time is
$\frac{4}{\pi}n^2\ln^2 n-(1+o(1))\frac{2}{\pi}n^2\ln n\ln\ln n$
with high probability; so, in~\eqref{eq_intro_MD}, the deviation from
the typical cover time is of larger order than the second-order term,
but of smaller order than the leading one, i.e., this is the regime of
intermediate (moderate) deviations.
At the scale of the second-order term itself, i.e., for $H=a\ln\ln n$,
we obtain, for every fixed $a>0$, upper and lower bounds for the
probability in~\eqref{eq_intro_MD} of the form $\exp(-\ln^{p}n)$ with
$p>0$; the two powers need not coincide for fixed~$a$, but both are
asymptotic to~$\frac{a}{2}$ as $a\to\infty$, see Corollary~\ref{c_CT_lnln}.
Let us also mention that a limit law for the (suitably centred and
rescaled) cover time of the two-dimensional torus was recently obtained
for the Brownian motion in~\cite{DRZ26} and for the continuous-time
simple random walk in~\cite{Z26}; such a result, however, does not give estimates as
in~\eqref{eq_intro_MD}, since the latter require control which is
uniform with respect to thresholds moving with~$n$.
We refer to~\cite{CP1}
for a discussion of the related literature.

Another phenomenon specific to the torus concerns certain kinds of
decreasing events, namely those which the walk can make occur by
avoiding a suitable sparse set of sites. For instance, consider the event
that there is no covered disk of radius~$n^\beta$, where $\beta\in(0,1)$,
at time $\frac{4}{\pi}\theta n^2\ln^2 n$ (it is atypical when
$\sqrt{\theta}>2\beta-1$). We show (see Corollary~\ref{c_no_cov_disk})
that, for fixed~$\beta$ and $\theta\geq\beta^2$, its probability is
$\exp(-n^{2(1-\beta)+o(1)})$ as $n\to\infty$: beyond the covering
threshold for the disks of radius~$n^\beta$, the power of~$n$ in the
decay exponent does not depend on~$\theta$, since the walk can avoid
a sparse set of sites which intersects all these disks. This is in
contrast with the cover time and the minimal local time, where the
exponent keeps growing with the deviation, and also with independent
excursions, where the corresponding cost is only polylogarithmic in~$n$,
but, for $\beta>\frac{1}{2}$, grows (at least) linearly in~$\theta$;
see Remark~\ref{r_no_plateau_exc},
which also shows that this probability still decreases with~$\theta$:
its logarithm is $-\theta n^{2(1-\beta)+o(1)}$, uniformly in $\theta\geq\beta^2$.

Let us recall the setup of~\cite{CP1}.
A field of \emph{local times} is $\ell=(\ell(x),x\in\Z^2)$
with $\ell(x)\in\Z_+:=\{0,1,2,\ldots\}$. For a finite $A\subset\Z^2$,
an event~$E^A\subset\Z_+^A$ is \emph{increasing} if $\ell\in E^A$
and $\ell'\geq\ell$ on~$A$ imply $\ell'\in E^A$, \emph{decreasing}
if its complement is increasing, and \emph{monotone} if it is
increasing or decreasing. A collection
$\EE=(E^A, A\subset\Z^2\text{ finite})$ is \emph{translation invariant}
if $\ell\in E^{A+x}$ is equivalent to $\ell(\cdot+x)\in E^A$ for all
finite~$A$ and all~$x$; such a collection is called
a \emph{global collection of events} (or simply a \emph{global event})
if~$E^A$ implies~$E^{A'}$ for all $A'\subset A$.
Next, $\B(x,r)=\{y:\|x-y\|\leq r\}$ is the discrete disk,
$\B(r):=\B(0,r)$, and~$\partial A$ is the internal boundary of~$A$.
For $r\geq 1$ and $N\in\Z_+$, we denote by~$\IP_r^{(N)}$
the law of the field of local times on~$\B(r)$ generated by~$N$
independent excursions between~$\B(r)$ and~$\partial\B(er)$, with
the starting points chosen according to the relative harmonic
measure~$\hm_{\B(r)}^{\B(er)}$ (see Section~\ref{s_exc_process}).
Finally, for increasing events, the thresholds are
\[
 k_r = \max\big\{j: \IP_r^{(j)}[E^{\B(r)}]\leq \tfrac{1}{7}\big\},
 \qquad
 k'_r = \min\big\{j: \IP_r^{(j)}[E^{\B(r)}]\geq \tfrac{6}{7}\big\}
\]
(with the same conventions as in~\cite{CP1} when these sets are
empty or unbounded).

Now, let $S=(S_j,j\geq 0)$ be the simple random walk on~$\Z^2_n$.
We write~$\IP_y$ for the law of the walk started at~$y$, and~$\IP$
when the starting point is chosen uniformly at random. Let
\[
 \ell_t(x) = \sum_{j=0}^{t}\1{S_j=x}, \qquad x\in\Z^2_n,
\]
be the field of local times at time~$t$.
Global collections $\EE=(E^A, A\subset\Z^2_n)$ of events on the torus
are defined in the same way as above, with the translations of the torus
and the distance on~$\Z^2_n$ induced by the Euclidean one (so that the
disks $\B(x,r)\subset\Z^2_n$ and the diameters of subsets of~$\Z^2_n$
are defined as before). From now on, $\EE$ is always a global collection of
monotone events on~$\Z^2_n$; it also induces a global collection
on~$\Z^2$, which we denote by the same letter (see below).
For $A\subset\Z^2_n$, we denote
by~$E^A(t)$ the event that~$E^A$ occurs for the field~$\ell_t$
(restricted to~$A$); we are interested in~$E^{\Z^2_n}(t)$, the event
that the global event occurs on the whole torus. For instance, for the
covering event $E^A=\{\ell(x)\geq 1\text{ for all }x\in A\}$ we have
$E^{\Z^2_n}(t)=\{\T_n\leq t\}$. Since~$\EE$ is global, we have
$E^{\Z^2_n}(t)\subset E^A(t)$ for all $A\subset\Z^2_n$. Also, since
$\Z^2_n+x=\Z^2_n$, the translation invariance of~$\EE$ means that
$\ell\in E^{\Z^2_n}$ if and only if $\ell(\cdot+x)\in E^{\Z^2_n}$, for
all $x\in\Z^2_n$; since the law of the walk is also invariant under the
translations of the torus, the starting point of the walk does not
matter:
\begin{equation}
\label{start_irrelevant}
 \IP_y\big[E^{\Z^2_n}(t)\big]=\IP\big[E^{\Z^2_n}(t)\big]
 \qquad\text{for all }y\in\Z^2_n\text{ and }t\geq 0.
\end{equation}

To compare the walk with independent excursions, note that the
canonical projection $\Z^2\to\Z^2_n$ preserves the distances on any
$A\subset\Z^2$ of diameter less than~$\frac{n}{2}$, and maps
$\B(\tilde x,r)$ onto $\B(\tilde x\bmod n,r)$ when $r<\frac{n}{4}$.
Identifying such~$A$ with their images, $\EE$ induces events~$E^A$
for all $A\subset\Z^2$ with $\diam(A)<\frac{n}{2}$; this family is
translation invariant and global, and, letting
$E^A=\bigcap_{A'\subset A:\,\diam(A')<n/2}E^{A'}$ for the other finite
$A\subset\Z^2$, we obtain a global collection on~$\Z^2$ in the sense
of~\cite{CP1}. In particular,
$\IP_r^{(N)}[E^{\B(r)}]$ and the thresholds $k_r,k'_r$ are well defined,
and, for $x\in\Z^2_n$ and $r<\frac{n}{4}$, $E^{\B(x,r)}(t)$ is the
event that~$E^{\B(r)}$ occurs for the field $z\mapsto\ell_t(x+z)$,
$z\in\B(r)$.

The walk is observed at deterministic times, which we parametrize as
follows: for $u\geq 0$, let
\begin{equation}
\label{df_t_n_u}
 t_n(u) = \big\lfloor \tfrac{2}{\pi}n^2u \big\rfloor.
\end{equation}
The reason is that, for any pair of nested disks $\B(x,r)$, $\B(x,er)$
(with~$r$ large and $er<n/2$), the mean time between the starts
of two consecutive excursions of the walk between~$\B(x,r)$
and~$\partial\B(x,er)$ is $\frac{2}{\pi}n^2(1+O(r^{-1}))$,
see Section~3.1 of~\cite{CP1}; so, on every scale, there are, on average,
approximately~$u$ such excursions up to time~$t_n(u)$.

We are interested in the probabilities of the events
$E^{\Z^2_n}(t)$ and $(E^{\Z^2_n}(t))^\complement$ for deterministic
times~$t$ at which they are atypical.
Let us stress that we do not discuss the events $E^{\B(x,r)}(t)$
with~$r$ of order~$n$: for these, one is essentially in the situation
of~\cite{CP1}, since the number of excursions around one disk of linear
size can be changed at a ``Gaussian'' cost (cf.\ Lemma~\ref{t_one_disk}
below). The whole torus is different because the total time is fixed:
the total number of excursions in a family of smaller disks that fills
the torus is essentially determined by the time
(see Lemma~\ref{l_excurs_control_R/r=e} below).
This leads to the following upper bound.
\begin{theo}
\label{t_torus_upper}
Fix $\delta\in(0,\frac{1}{2}]$. There exist a universal constant
$c_1>0$ and positive constants $c_2,C_1,k_0$ (depending only
on~$\delta$) such that the following holds
for any global collection~$\EE$ of monotone events.
Let $k\geq k_0$, $1\leq g\leq k$, let $m\geq 1$ be an integer,
and abbreviate
\[
 r_m=\frac{n}{e^3mk}, \qquad
 \psi = \IP_{r_m}^{(\lceil k-(1-\delta)g\rceil)}\big[E^{\B(r_m)}\big]
  + C_1\exp\Big(-\frac{c_2g^2}{k\ln k}\Big)
\]
if the events are increasing; if they are decreasing, then
$\lceil k-(1-\delta)g\rceil$ is replaced by $\lfloor k+(1-\delta)g\rfloor$
in the definition of~$\psi$.
If $r_m\geq k^2$ and
$\psi\leq\big(\frac{c_1\delta g}{k}\big)^2$, then
\begin{equation}
\label{eq_torus_upper}
 \IP\big[E^{\Z^2_n}(t_n(k\mp g))\big]
 \leq C_1\,\psi^{\frac{c_1\delta g}{k}m^2},
\end{equation}
where the sign is~``$-$'' for increasing events and~``$+$'' for decreasing ones.
\end{theo}
Informally, for increasing events, \eqref{eq_torus_upper} means that,
for the event to occur on the torus at time $t_n(k-g)$, it has to occur
on a proportion (of order $\delta g/k$) of~$m^2$ ``almost independent''
disks of radius~$r_m$, each of which receives (in the appropriate units)
at most $k-(1-\delta)g$ excursions; the decreasing case is discussed
in Remark~\ref{r_decreasing}~(i) below. The factor~$k$ in the definition
of~$r_m$ is the ratio of the radii of the nested disks used in the proof;
since, in the applications, $k$ is of polylogarithmic order, this is
harmless for the leading exponents (and it is accounted for in
Corollary~\ref{c_CT_lnln}). No assumptions on the thresholds are made in
Theorem~\ref{t_torus_upper}; in applications (say, to increasing events),
one takes~$k$ close to~$k_n$ and~$m$ as large as possible with
$k-(1-\delta)g<k_{r_m}$, see Section~\ref{s_appl}.

As for the lower bounds, an additional property is needed, because
a global event on the torus need not be determined by what happens
in the disks of a covering family.
\begin{df}
\label{df_local}
We say that~$\EE$ is \emph{$b$-local} (where $b\geq 1$) if, for all
$A\subset\Z^2_n$,
\[
 E^A = \bigcap_{A'\subset A:\,\diam(A')\leq b}E^{A'},
\]
i.e., whenever $(E^A)^\complement$ occurs, it is witnessed on a set
of diameter at most~$b$.
\end{df}
For example, the covering event is $1$-local, and so are
the events $\{\min_{x\in A}\ell(x)\geq v\}$ and
$\{\max_{x\in A}\ell(x)\leq v\}$; the event
``$A$ does not contain a covered disk
of radius~$b$'' is $2b$-local.
\begin{theo}
\label{t_torus_lower}
There exist universal positive constants $c_3,C_2,C_3,s_0$ such that
the following holds for any global collection~$\EE$ of increasing
events. Let $s_0\leq s\leq n/60$ be such that~$\EE$ is
$\frac{s}{2}$-local and $k'_s<\infty$, let $1\leq g\leq u\leq s$,
and abbreviate
\[
 \hpsi = \IP_s^{(\lfloor u-g\rfloor)}\big[(E^{\B(s)})^\complement\big]
  + C_3\exp\Big(-\frac{c_3g^2}{u\ln\frac{n}{s}}\Big).
\]
If $g\geq C_3(1+\hpsi k'_s)$, then
\begin{equation}
\label{eq_torus_lower}
 \IP\big[E^{\Z^2_n}(t_n(u))\big]
 \geq \exp\Big(-C_2\frac{n^2}{s^2}\big(1+\hpsi k'_s\big)\Big).
\end{equation}
\end{theo}
Here, $\hpsi$ is an upper bound for the probability that the event
fails to occur on a disk of radius~$s$ at time~$t_n(u-\frac{g}{2})$
(see Lemma~\ref{t_one_disk} below).
Sharp lower bounds for the probability of covering too early may be
nontrivial in general, see~\cite{LSX26}; here, we let the walk evolve
freely up to time~$t_n(u-\frac{g}{2})$, and then use the remaining time
to ``repair'' the disks of radius~$s$ where the event still does not
occur. The cost of repairing one disk is $e^{-O(k'_s)}$; this is
affordable, since the number of the disks to be repaired is typically
much smaller than their total number, while
passing through each of the other disks only costs a constant factor.
In~\cite{CGPV13}, instead, the torus is divided
into boxes which the walk visits one by one, covering each of them
``from scratch'' during its own portion of the time; this is more costly,
since the probability of covering one box is then only bounded from below
by $\exp(-c\ln^{10}n)$ (see Section~3.2 of~\cite{CGPV13}).

\begin{rem}
\label{r_decreasing}
\begin{itemize}
\item[(i)] In the proof of Theorem~\ref{t_torus_upper} for increasing
events, we use the fact that,
since the total number of excursions on the scale of the boxes is
essentially determined by the time, many boxes must receive \emph{fewer}
excursions than they should. In the decreasing case, the same
reasoning only shows that the boxes receive \emph{more} excursions than
they should in total; a priori, a small number of boxes could absorb
a very large number of excursions. However, this is not cheaper than
spreading the excess over many boxes: for decreasing events, the field
generated by $j_1+j_2$ independent excursions is the sum of two
independent fields, each of which has to make the event occur, so
\begin{equation}
\label{eq_submult}
 \IP_r^{(j_1+j_2)}\big[E^{\B(r)}\big]
 \leq \IP_r^{(j_1)}\big[E^{\B(r)}\big]\,\IP_r^{(j_2)}\big[E^{\B(r)}\big]
 \qquad\text{for all }j_1,j_2\in\Z_+
\end{equation}
(and the same holds with $\IP_{r,R}^{(\cdot)}$, defined in
Section~\ref{s_exc_process}, in place of~$\IP_r^{(\cdot)}$). That is,
if~$N$ excursions are typically too many for the event to occur in
a box, then a box which receives~$jN$ excursions costs at least the
$j$th power of the cost of a box which receives~$N$ of them.
Together with the decoupling of Lemma~\ref{l_decoupling}, this
reduces the problem to a large deviation estimate for a sum
of independent random variables, see Section~\ref{s_proofs}.
\item[(ii)] For decreasing events, lower bounds depend on whether
the excess time can be spent somewhere without destroying the event.
For the event that there is no covered disk of radius~$b$, the walk can
spend it outside a sparse set of sites, which leads to a lower bound
matching the upper bound of Theorem~\ref{t_torus_upper} in a certain
regime (see Proposition~\ref{p_avoid} and Corollary~\ref{c_no_cov_disk}
below). For the event that the maximal local time does not exceed~$v$,
this is impossible, and we only have the upper bound (see
Corollary~\ref{c_max_LT} and the discussion after it).
\end{itemize}
\end{rem}

Finally, we consider the case when the event atypically
\emph{does not} occur on the torus (e.g., the torus is covered too late).
\begin{theo}
\label{t_torus_fails}
There exist universal positive constants $c_4,C_4,C_5$ such that
the following holds for all large enough~$n$, all
$1\leq g\leq u\leq n/60$, and any global collection~$\EE$
of increasing events:
\begin{equation}
\label{eq_torus_fails_lower}
\IP\big[(E^{\Z^2_n}(t_n(u)))^\complement\big]
 \geq \IP_{n/60}^{(\lceil u+g\rceil)}
 \big[(E^{\B(n/60)})^\complement\big] - C_4e^{-c_4g^2/u},
\end{equation}
and, if~$\EE$ is also $\frac{n}{120}$-local,
\begin{equation}
\label{eq_torus_fails_upper}
\IP\big[(E^{\Z^2_n}(t_n(u)))^\complement\big]
 \leq C_5\Big(\IP_{n/60}^{(\lfloor u-g\rfloor)}
 \big[(E^{\B(n/60)})^\complement\big] + C_4e^{-c_4g^2/u}\Big).
\end{equation}
For global collections of decreasing events, the same holds
with $\lceil u+g\rceil$ and $\lfloor u-g\rfloor$ interchanged.
\end{theo}
By Theorem~1.2 of~\cite{CP1} (see also the discussion after it),
the probabilities for the excursions
in~\eqref{eq_torus_fails_lower}--\eqref{eq_torus_fails_upper}
typically decay much slower than the ``Gaussian'' term $e^{-c_4g^2/u}$;
so, in this regime, the deviation probabilities for the torus are
essentially the same as for independent excursions: for the event not
to occur on the torus, it is enough that the complementary event occurs
on one disk of linear size, where the walk can be compared to
independent excursions up to an error of Gaussian type
(see Lemma~\ref{t_one_disk} below).
Note also that some locality assumption is needed
in~\eqref{eq_torus_fails_upper}, since it compares the torus to
a single disk: for instance, for the (increasing) global events
$E^A=\{$there are no uncovered $x,y\in A$ at distance at least
$n/10\}$, the event~$E^{\B(n/60)}$ always occurs, so that the
right-hand side of~\eqref{eq_torus_fails_upper} is at most
$C_4C_5e^{-c_4g^2/u}$, while its left-hand side is close to~$1$
when~$t_n(u)$ is much smaller than the cover time;
therefore, for this collection, \eqref{eq_torus_fails_upper} fails
as soon as $g/\sqrt{u}$ is large.

Throughout the paper, $c,c',C,C',\ldots$ denote positive constants
whose values may change from line to line, while a constant with
a numerical index (such as~$c_2$ or~$C_1$) keeps its value in the
statement where it is introduced, in its proof, and wherever this
statement is used later. Unless their dependence on
some parameters (such as~$\delta$ in Theorem~\ref{t_torus_upper})
is indicated, all the constants,
including those implied in the $O(\cdot)$-notation, are universal;
in any case, they never depend on~$n$ or on the collection~$\EE$,
so that our results apply to collections which themselves depend
on~$n$ (as in Section~\ref{s_appl}). Noninteger numbers of excursions
(or of disks) are rounded down unless indicated otherwise, while the
radii of the disks may be arbitrary positive reals.

In Section~\ref{s_appl}, we deduce from the above results estimates
for the cover time, for the extrema of local times, and for the event
that there is no covered disk of a given radius.
The tools are collected in Section~\ref{s_prelim}; the two main new
ones are Lemma~\ref{l_excurs_control_R/r=e}, which controls the total number
of excursions in a family of disks filling the torus (without any
divisibility assumptions on its mesh), and Lemma~\ref{l_decoupling},
which decouples the excursions in well-separated disks.
The proofs of
Theorems~\ref{t_torus_upper}--\ref{t_torus_fails} are given
in Section~\ref{s_proofs}, together with a refinement of the proof of
Theorem~\ref{t_torus_upper} which is needed for
Corollary~\ref{c_CT_lnln}~(ii) with small~$a$.

\section{Applications}
\label{s_appl}
As in~\cite{CP1}, the estimates of this section follow from
the main results once the typical behaviour of the thresholds
is known.

\subsection{Cover time}
\label{s_appl_CT}
For the covering event, recall from Section~2.1
of~\cite{CP1} that
\begin{equation}
\label{eq_cov_thresholds}
 k_r = 2\ln^2 r-(1+o(1))\ln r\ln\ln r, \qquad
 k'_r = 2\ln^2 r-(1+o(1))\ln r\ln\ln r
\end{equation}
as $r\to\infty$, and abbreviate
$\hk_r^{H}=2\ln^2 r - \ln r\ln\ln r+ H\ln r$. Note that
\[
 t_n(\hk_n^{H}) = \tfrac{4}{\pi}n^2\ln^2 n
  +\tfrac{2}{\pi}n^2\ln n\,(H-\ln\ln n)+O(1).
\]
Recall also that Corollaries~2.1 and~2.2 of~\cite{CP1} state that,
for fixed $\eps>0$ and $\gamma\in(0,2)$, there are positive constants
$c,c',C,C'$ such that, for all large enough~$r$
and $\eps\ln\ln r\leq H\leq\gamma\ln r$,
\begin{equation}
\label{eq_cov_excursions}
 e^{-CH^2}\leq\IP_r^{(\hk_r^{-H})}\big[E^{\B(r)}\big]\leq e^{-cH^2},
 \qquad
 e^{-C'H}\leq\IP_r^{(\hk_r^{H})}\big[(E^{\B(r)})^\complement\big]
 \leq e^{-c'H}.
\end{equation}

We begin with the case when the torus is covered too early.
\begin{cor}
\label{c_CT_LD}
Fix $\gamma_0\in(0,1)$, and assume that $H=H_n$ is such that
$H/\ln\ln n\to\infty$ as $n\to\infty$ and $H\leq 2(1-\gamma_0)\ln n$.
Denote
\begin{equation}
\label{df_omega_H}
 \omega_H = 1-\sqrt{1-\frac{H}{2\ln n}}\, .
\end{equation}
Then
\begin{equation}
\label{eq_CT_early}
 \IP\big[\T_n\leq t_n(\hk_n^{-H})\big]
  = \exp\big(-n^{2\omega_H(1+o(1))}\big).
\end{equation}
\end{cor}
Note that $\frac{H}{4}\leq\omega_H\ln n\leq\frac{H}{2}$, and that
$n^{1-\omega_H}$ is the scale where $2\ln^2 n-H\ln n$ excursions are
(to the leading order) what is needed to cover a disk:
$2\ln^2 n^{1-\omega_H}=2\ln^2 n-H\ln n$.
If $H/\ln n\to 0$, then $\omega_H\ln n=(1+o(1))\frac{H}{4}$,
so~\eqref{eq_CT_early} becomes~\eqref{eq_intro_MD}.
On the other hand, for $\gamma\in(0,1)$ and
$H=2(1-\gamma)\ln n-\ln\ln n$ we have
$t_n(\hk_n^{-H})=t_n(2\gamma\ln^2 n)$ and
$\omega_H=1-\sqrt{\gamma}+o(1)$, so we recover~\eqref{eq_CGPV13}.

\begin{proof}[Proof of Corollary~\ref{c_CT_LD}.]
Abbreviate $x=\frac{H}{2\ln n}\in(0,1-\gamma_0]$, so that
$(1-\omega_H)^2=1-x$. It is elementary to obtain that there
exists a (large enough) constant~$K$, depending only on~$\gamma_0$,
such that, for all small enough $\delta>0$ and all~$x$ as above,
\begin{equation}
\label{omega_elementary}
 \big(1-(1-K\delta)\omega_H\big)^2\geq 1-(1-3\delta)x,
 \qquad
 \big(1-(1+K\delta)\omega_H\big)^2\leq 1-(1+3\delta)x .
\end{equation}
Fix such~$K$ and~$\delta$ (we also assume that
$(1+K\delta)(1-\sqrt{\gamma_0})<1$). In the estimates below, we use
(mostly without mentioning it explicitly) that $\ln\ln n=o(H)$
and that $\omega_H\ln n\geq\frac{H}{4}$.

For the upper bound, we use
Theorem~\ref{t_torus_upper} with $k=2\ln^2 n$,
$g=(H+\ln\ln n)\ln n$ (so that $k-g=\hk_n^{-H}$), and
$m=\lfloor n^{(1-K\delta)\omega_H}\rfloor$. Then
$\ln\frac{n}{r_m}=(1-K\delta+o(1))\omega_H\ln n$, so,
by~\eqref{omega_elementary},
\[
 \hk_{r_m}^{-\delta H}\geq 2\ln^2 r_m-O(\ln n\ln\ln n)-\delta H\ln n
  \geq 2\ln^2 n - (1-2\delta+o(1))H\ln n,
\]
while $k-(1-\delta)g=2\ln^2 n-(1-\delta+o(1))H\ln n$.
Therefore, for all large enough~$n$, we have
$\lceil k-(1-\delta)g\rceil\leq\hk_{r_m}^{-\delta H}$,
and~\eqref{eq_cov_excursions} implies that the first term in the
definition of~$\psi$ is at most $e^{-c\delta^2H^2}$. Since
$\frac{g^2}{k\ln k}\geq\frac{H^2}{6\ln\ln n}\geq H$ for all large
enough~$n$, the second one is at most $C_1e^{-c_2H}$, and we obtain
that $\psi\leq e^{-cH}$ (with~$c$ depending on~$\delta$ and~$\gamma_0$);
note that this is indeed less than
$\big(\frac{c_1\delta g}{k}\big)^2$, which is of order
$(H/\ln n)^2$, because $H/\ln\ln n\to\infty$.
Then, \eqref{eq_torus_upper} gives
\[
 \IP\big[\T_n\leq t_n(\hk_n^{-H})\big]
 \leq C_1\exp\Big(-\frac{cH^2}{\ln n}n^{2(1-K\delta)\omega_H}\Big)
 \leq \exp\big(-n^{2(1-2K\delta)\omega_H}\big)
\]
for all large enough~$n$ (recall that
$n^{K\delta\omega_H}\geq e^{K\delta H/4}$).

For the lower bound, we use Theorem~\ref{t_torus_lower}
(the covering event is $1$-local) with
$u=\hk_n^{-H}$, $s=n^{1-(1+K\delta)\omega_H}$, and
$g=\frac{\delta}{2}H\ln n$.
By~\eqref{omega_elementary},
\[
 \hk_s^{\delta H} \leq 2\ln^2 s+\delta H\ln n
 \leq 2\ln^2 n-(1+2\delta)H\ln n,
\]
so $\lfloor u-g\rfloor\geq\hk_s^{\delta H}$ for all large enough~$n$.
Then, \eqref{eq_cov_excursions} shows that the first term in the
definition of~$\hpsi$ is at most $e^{-c\delta H}$,
and (since $\ln\frac{n}{s}\leq H$) the second one is at most
$C_3e^{-c\delta^2 H}$. Since $k'_s\leq 2\ln^2 n$
by~\eqref{eq_cov_thresholds}, we have
$\hpsi k'_s\leq Ce^{-cH}\ln^2 n\to 0$, and~\eqref{eq_torus_lower} implies that
\[
 \IP\big[\T_n\leq t_n(\hk_n^{-H})\big]
 \geq \exp\big(-2C_2n^{2(1+K\delta)\omega_H}\big)
 \geq \exp\big(-n^{2(1+2K\delta)\omega_H}\big)
\]
for all large enough~$n$. Since~$\delta$ is arbitrary, this
proves~\eqref{eq_CT_early}.
\end{proof}

When~$H$ is of order~$\ln\ln n$, the above choice of the parameters
does not give matching bounds: the scales of
Theorems~\ref{t_torus_upper} and~\ref{t_torus_lower} are separated
from the ``critical'' one by factors which are powers of~$\ln n$ (and
hence comparable to~$e^{H}$). Choosing them more carefully, we still
obtain bounds of the same form as in~\eqref{eq_intro_MD}, although they
only match in the limit $a\to\infty$, where $a=H/\ln\ln n$:
\begin{cor}
\label{c_CT_lnln}
Let $H=a\ln\ln n$, where $a>0$.
\begin{itemize}
\item[(i)] There exists a universal constant~$C>0$ such that, for any~$a$,
\begin{equation}
\label{eq_CT_lnln_lower}
 \IP\big[\T_n\leq t_n(\hk_n^{-H})\big]
 \geq\exp\big(-\ln^{a/2+C(1+\sqrt{a})}n\big)
\end{equation}
for all large enough~$n$ (depending on~$a$).
\item[(ii)] There exist a universal constant $c>0$ and a function
$\kappa:(0,\infty)\to(0,\infty)$ such that $\kappa(a)\geq c\min\{a,1\}$
for all $a>0$, $\kappa(a)/a\to\frac{1}{2}$ as $a\to\infty$, and,
for any $a>0$,
\begin{equation}
\label{eq_CT_lnln}
 \IP\big[\T_n\leq t_n(\hk_n^{-H})\big]
 \leq\exp\big(-\ln^{\kappa(a)}n\big)
\end{equation}
for all large enough~$n$ (depending on~$a$).
\end{itemize} 
\end{cor}
Since $C(1+\sqrt{a})=o(a)$ as $a\to\infty$, the exponents of~$\ln n$
in~\eqref{eq_CT_lnln_lower} and~\eqref{eq_CT_lnln} are both
$(1+o(1))\frac{a}{2}$ as $a\to\infty$; compare to~\eqref{eq_intro_MD},
where $e^{H/2}=\ln^{a/2}n$. For fixed~$a$, these bounds do not match.

\begin{proof}
Abbreviate $L=\ln n$; in the estimates below, $a$ is fixed, and we assume
that~$n$ is large enough. To prove~(i), let $B\geq 1$ (to be chosen below,
depending only on~$a$), and use Theorem~\ref{t_torus_lower} (the covering
event is $1$-local) with $u=\hk_n^{-H}$, $s=nL^{-q}$ with
$q=\frac{1}{4}(a+3B)$, and $g=BL\ln L$. Then $\ln s=L-q\ln L$, so
\[
 \hk_s^{B\ln L}=2L^2-\big(4q+1-B+o(1)\big)L\ln L
 =2L^2-\big(a+2B+1+o(1)\big)L\ln L,
\]
while $u-g=2L^2-(a+B+1)L\ln L$; therefore,
$\lfloor u-g\rfloor\geq\hk_s^{B\ln L}$. So, \eqref{eq_cov_excursions}
(used with $\eps=\gamma=1$; note that $B\ln L\geq\ln\ln s$) implies that
the first term in the definition of~$\hpsi$ is at most~$L^{-c'B}$, with
a universal $c'>0$; since $\ln\frac{n}{s}=q\ln L$ and $u\leq 2L^2$, the
second one is at most
$C_3\exp\big(-\frac{c_3B^2L^2\ln^2L}{2L^2\cdot q\ln L}\big)
=C_3L^{-2c_3B^2/(a+3B)}$. Now, let $B=C'(1+\sqrt{a})$, where the
universal constant~$C'$ is large enough so that $c'B\geq 3$ and
$2c_3B^2\geq 3(a+3B)$ (note that $(1+\sqrt{a})^2\geq\max\{1+a,1+\sqrt{a}\}$).
Then
$\hpsi\leq(1+C_3)L^{-3}$, so, since $k'_s\leq 2L^2$
by~\eqref{eq_cov_thresholds}, we have $\hpsi k'_s\leq 1$ and
$g\geq C_3(1+\hpsi k'_s)$. Then, \eqref{eq_torus_lower} gives
\[
 \IP\big[\T_n\leq t_n(\hk_n^{-H})\big]
 \geq\exp\big(-2C_2L^{2q}\big)\geq\exp\big(-L^{a/2+2B}\big),
\]
since $2q=\frac{a}{2}+\frac{3B}{2}$; this proves~(i) with $C=2C'$.

As for~(ii), note that the probability in~\eqref{eq_CT_lnln} is
nonincreasing in~$a$; so, by Proposition~\ref{p_CT_small_a} below
(see also Remark~\ref{r_CT_small_a}), \eqref{eq_CT_lnln} holds with
$c_9\min\{a,1\}$ in place of~$\kappa(a)$ for every $a>0$. Therefore,
it is enough to show that, for every
$\eps\in(0,1)$, \eqref{eq_CT_lnln} holds with $(1-\eps)\frac{a}{2}$ in
place of~$\kappa(a)$ for all large enough~$a$ (depending on~$\eps$) and
then all large enough~$n$: indeed, then the maximum of $c_9\min\{a,1\}$
and $(1-\eps(a))\frac{a}{2}$, where $\eps(a)\downarrow 0$ sufficiently
slowly as $a\to\infty$, is the required function~$\kappa$ (with $c=c_9$).
So, fix $\eps\in(0,1)$, abbreviate $B=\frac{\eps a}{8}$,
and assume that~$a$ is large enough (depending on~$\eps$).
We use Theorem~\ref{t_torus_upper} with
$\delta=\frac{\eps}{8}$, $k=2L^2$, $g=(a+1)L\ln L$ (so that
$k-g=\hk_n^{-H}$), and $m=\lfloor L^p\rfloor$ with
$p=\frac{1}{4}(1-\frac{\eps}{2})a$. Then
$\ln r_m=L-(p+2)\ln L+O(1)$, so
\[
 \hk_{r_m}^{-B\ln L}=2L^2-\big(4p+9+B+o(1)\big)L\ln L,
\]
while $k-(1-\delta)g=2L^2-(1-\frac{\eps}{8})(a+1)L\ln L$, and
$(1-\frac{\eps}{8})(a+1)-(4p+9+B)=\frac{\eps a}{4}-8-\frac{\eps}{8}>0$;
therefore, $\lceil k-(1-\delta)g\rceil\leq\hk_{r_m}^{-B\ln L}$.
So, \eqref{eq_cov_excursions} implies that the first term in the
definition of~$\psi$ is at most $e^{-cB^2\ln^2 L}$; since
$\frac{g^2}{k\ln k}=(\frac{1}{4}+o(1))(a+1)^2\ln L$, the second one is
at most $C_1L^{-c_2(a+1)^2/5}$ (here, $c_2$ and~$C_1$ correspond to
$\delta=\frac{\eps}{8}$). Hence $\psi\leq L^{-3}$, which is less than
$(\frac{c_1\delta g}{k})^2$, and~\eqref{eq_torus_upper} gives
\[
 \IP\big[\T_n\leq t_n(\hk_n^{-H})\big]
 \leq C_1\exp\Big(-\frac{c_1\eps(a+1)\ln L}{16L}\,m^2\cdot 3\ln L\Big)
 \leq\exp\big(-L^{(1-\eps)a/2}\big),
\]
since $m^2\geq\frac{1}{2}L^{2p}$ and
$2p-1-\frac{(1-\eps)a}{2}=\frac{\eps a}{4}-1>0$.
\end{proof}
\begin{rem}
\label{r_CT_small_a}
For small~$a$, the upper bound in Corollary~\ref{c_CT_lnln}~(ii) cannot
be obtained from Theorem~\ref{t_torus_upper} directly. Indeed, abbreviate
$L=\ln n$ and $u=\hk_n^{-H}=2L^2-(a+1)L\ln L$. Since $k\geq u$, we have
$r_m\leq\frac{n}{e^3k}$, and, by~\eqref{eq_cov_thresholds}, the covering
threshold on this scale is at most $2L^2-(9+o(1))L\ln L$; so, for $a<8$,
already~$u$ independent excursions cover~$\B(r_m)$ with high
probability, and~$\psi$ is not small. For larger~$a$, the error term in
the definition of~$\psi$ is only a negative power of~$L$ (with exponent
of order~$c_2a^2$), while~$\psi$ must not exceed
$(\frac{c_1\delta g}{k})^2$, which is of order $(\frac{\ln L}{L})^2$.
In the proof of Proposition~\ref{p_CT_small_a} (which gives~(ii) for
$a\leq 1$), the proof of Theorem~\ref{t_torus_upper} is modified in two
ways. First, the ratio of the radii of the nested disks is~$L^{c_9a}$
instead of~$k$; for such ratios, the window in the sandwich of
Lemma~\ref{l_decoupling} is too large, and we use
Lemma~\ref{l_decoupling_LD} instead. Second, the single-disk
estimate~\eqref{eq_count_one_pair} shows that, with high probability,
no box receives very few excursions; this guarantees a proportion of order
$L^{-c_9a/2}$ (instead of $\frac{\ln L}{L}$) of boxes which receive
fewer excursions than they should, so that the error term in the
definition of~$\psi$ only has to be smaller than a small power of~$L$.
\end{rem}

When the torus is covered too late, we have the same behaviour as
for independent excursions:
\begin{cor}
\label{c_CT_late}
 Assume that $\eps \ln\ln n \leq H\leq \gamma \ln n$,
 where $\eps>0$ and $\gamma\in(0,2)$.
 Then, there exist positive constants~$c,C$
 (depending only on~$\eps$ and~$\gamma$) such that,
 for all large enough~$n$,
\begin{equation}
\label{eq_CT_late}
 e^{-C H} \leq \IP\big[\T_n> t_n(\hk_n^{H})\big]
 \leq e^{-c H}.
\end{equation}
\end{cor}

\begin{proof}
We use Theorem~\ref{t_torus_fails} (recall that the covering event
is $1$-local) with $u=\hk_n^{H}$ and $g=\eta H\ln n$, where $\eta\in(0,\frac{1}{2}]$ is such that
$(1+2\eta)\gamma<2$. Since
$\ln^2\frac{n}{60}=\ln^2 n-2\ln 60\ln n+\ln^2 60$, for all large
enough~$n$ we have
\[
 \hk_{n/60}^{H/2} \leq \lfloor u-g\rfloor \leq
 \lceil u+g\rceil \leq \hk_{n/60}^{(1+2\eta)H}
\]
(for the last inequality, recall that $H\geq\eps\ln\ln n$).
Then, \eqref{eq_CT_late} follows from
\eqref{eq_torus_fails_lower}--\eqref{eq_torus_fails_upper}
and~\eqref{eq_cov_excursions}, since the error term there is
$C_4e^{-c_4g^2/u}=O(e^{-cH^2})$, which is negligible compared
to the lower bound $e^{-C'(1+2\eta)H}$ for the excursions.
\end{proof}
As in~\cite{CP1}, we note that the estimates in~\eqref{eq_CT_late}
are not the sharpest ones that can be obtained (for example,
the union bound over the sites of the torus gives the upper bound
$e^{-(1+o(1))(H-\ln\ln n)}$, which is better for large~$H$).

\subsection{Extrema of local times}
\label{s_appl_LT}
Theorems~\ref{t_torus_upper} and~\ref{t_torus_lower} work
for other increasing global events as well. As an example, consider
the minimal local time on the torus,
$\ttL_n(t)=\min_{x\in\Z^2_n}\ell_t(x)$, and recall the notation
$\lambda^-(\theta)=\frac{4}{\pi}(\sqrt{\theta}-1)^2$ from Section~2.3
of~\cite{CP1}: for $\theta>1$, with $2\theta\ln^2 r$ independent
excursions the minimal local time on~$\B(r)$ is
$(\lambda^-(\theta)+o(1))\ln^2 r$ with high probability, uniformly
in~$\theta$ on compact subsets of~$(1,\infty)$.
\begin{cor}
\label{c_min_LT}
Let $\theta>1$ and $\delta\in(0,1)$ be such that
$\omega_-:=\sqrt{\theta}\big(1-\sqrt{1-\delta}\big)<1$. Then
\begin{equation}
\label{eq_min_LT}
 \IP\big[\ttL_n\big(t_n(2(1-\delta)\theta\ln^2 n)\big)
 \geq\lambda^-(\theta)\ln^2 n\big]
 = \exp\big(-n^{2\omega_-+o(1)}\big).
\end{equation}
\end{cor}

\begin{proof}
Consider the ($1$-local) collection of increasing events
$E^A=\{\min_{x\in A}\ell(x)\geq\lambda^-(\theta)\ln^2 n\}$.
For $r=n^{1-y+o(1)}$ with $y\in(0,1)$ we have
$\lambda^-(\theta)\ln^2 n=(\lambda^-(\theta_y)+o(1))\ln^2 r$,
where~$\theta_y$ is such that
$(1-y)\sqrt{\theta_y}=\sqrt{\theta}-y$; so, by the above fact and monotonicity,
$N$ independent excursions make~$E^{\B(r)}$ occur with probability
converging to~$0$ if $N\leq 2(1-\eps)(\sqrt{\theta}-y)^2\ln^2 n$,
and to~$1$ if $N\geq 2(1+\eps)(\sqrt{\theta}-y)^2\ln^2 n$
(in particular, $k'_r\leq C\ln^2 n$).
Note that $(\sqrt{\theta}-y)^2>(1-\delta)\theta$ if and only if $y<\omega_-$.
The rest of the proof is analogous to that
of Corollary~\ref{c_CT_LD} (and simpler, since only fixed values
of the parameters are considered): for the upper bound we use
Theorem~\ref{t_torus_upper} with $k=2\theta\ln^2 n$, $g=\delta k$,
$m=\lfloor n^{y}\rfloor$ for $y<\omega_-$, and a small enough
(depending on~$y$) parameter~$\delta_1$ in place of~$\delta$ there
(then, $\psi\to 0$); for the lower
bound, we use Theorem~\ref{t_torus_lower} with
$u=2(1-\delta)\theta\ln^2 n$, $s=n^{1-y}$ for $y\in(\omega_-,1)$,
and $g=\eps'\ln^2 n$ with a small enough~$\eps'$
(then, $\hpsi\to 0$, so $g\geq C_3(1+\hpsi k'_s)$ for all large
enough~$n$).
\end{proof}
Note that $\omega_-<1$ if and only if $(1-\delta)\theta>(\sqrt{\theta}-1)^2$,
i.e., if and only if the average local time
$\frac{4}{\pi}(1-\delta)\theta\ln^2 n\,(1+o(1))$
exceeds~$\lambda^-(\theta)\ln^2 n$; if $(1-\delta)\theta<(\sqrt{\theta}-1)^2$,
the event in~\eqref{eq_min_LT} is empty for all large enough~$n$.

For decreasing events, we have the following counterpart of
Corollary~\ref{c_min_LT}. Consider the maximal local time
$\hL_n(t)=\max_{x\in\Z^2_n}\ell_t(x)$, and recall the notation
$\lambda^+(\theta)=\frac{4}{\pi}(1+\sqrt{\theta})^2$ from Section~2.3
of~\cite{CP1}: for $\theta>0$, with $2\theta\ln^2 r$ independent
excursions the maximal local time on~$\B(r)$ is
$(\lambda^+(\theta)+o(1))\ln^2 r$ with high probability.
\begin{cor}
\label{c_max_LT}
Let $\theta>0$ and $\delta>0$ be such that
$\omega_+:=\sqrt{\theta}\big(\sqrt{1+\delta}-1\big)<1$. Then
\begin{equation}
\label{eq_max_LT}
 \IP\big[\hL_n\big(t_n(2(1+\delta)\theta\ln^2 n)\big)
 \leq\lambda^+(\theta)\ln^2 n\big]
 \leq \exp\big(-n^{2\omega_+-o(1)}\big).
\end{equation}
\end{cor}

\begin{proof}
Consider the ($1$-local) collection of decreasing events
$E^A=\{\max_{x\in A}\ell(x)\leq\lambda^+(\theta)\ln^2 n\}$.
For $r=n^{1-y+o(1)}$ with $y\in(0,1)$ we have
$\lambda^+(\theta)\ln^2 n=(\lambda^+(\hat\theta_y)+o(1))\ln^2 r$,
where~$\hat\theta_y$ is such that
$(1-y)\sqrt{\hat\theta_y}=\sqrt{\theta}+y$; so, by the above fact and
monotonicity, $N$ independent excursions make~$E^{\B(r)}$ occur with
probability converging to~$0$ if $N\geq 2(1+\eps)(\sqrt{\theta}+y)^2\ln^2 n$.
Note that $(\sqrt{\theta}+y)^2<(1+\delta)\theta$ if and only if $y<\omega_+$.
As in the proof of Corollary~\ref{c_min_LT}, we then use
Theorem~\ref{t_torus_upper} (now for decreasing events) with
$k=\frac{2(1+\delta)}{1+\eta}\theta\ln^2 n$ and $g=\eta k$, where
$\eta=\min\{\delta,1\}$ (so that $k+g=2(1+\delta)\theta\ln^2 n$),
$m=\lfloor n^{y}\rfloor$ for $y<\omega_+$, and a small enough
(depending on~$y$) parameter~$\delta_1$ in place of~$\delta$ there
(then, $\psi\to 0$).
\end{proof}
As for the minimal local time, $\omega_+<1$ if and only if the
average local time is less than~$\lambda^+(\theta)\ln^2 n$; if
$\omega_+>1$, the event in~\eqref{eq_max_LT} is empty for all large
enough~$n$.

We conjecture that the bound~\eqref{eq_max_LT} is sharp, i.e., that the
probability there is $\exp\big(-n^{2\omega_++o(1)}\big)$. Neither the
``repairing'' strategy of Theorem~\ref{t_torus_lower} nor the avoidance
strategy of Proposition~\ref{p_avoid} below is available here (see
Remark~\ref{r_decreasing}~(ii)). Heuristically, for $y\in(\omega_+,1)$,
if the large deviation bound for the excursion counts in the proof
of Theorem~2.3 of~\cite{CP1} carries over to the
walk on the torus at a deterministic time, then the expected number of
boxes of radius~$n^{1-y}$ (in a family which covers the torus) that
receive too many excursions for the desired bound on the local times
is $n^{f(y)+o(1)}$, where $f(y)=2y-2(y-\omega_+)^2/y\to 2\omega_+$ as
$y\downarrow\omega_+$. If these boxes could be ``frozen'' (i.e., avoided
by the walk once their counts reach this level) at a polynomial cost per
box, without affecting the other boxes too much, this would give the
conjectured exponent; this remains to be proved.

\subsection{Absence of covered disks}
\label{s_appl_disks}
Now, consider the decreasing event that there is no covered disk of
a given radius $b<\frac{n}{4}$, i.e., the collection
\[
 E^A=\big\{\text{there is no~$x$ such that $\B(x,b)\subset A$ and
 $\ell\geq 1$ on $\B(x,b)$}\big\}
\]
(which is $2b$-local), and abbreviate
$F_b(t)=E^{\Z^2_n}(t)$. Here, the walk can make the event occur at an
arbitrarily late time by avoiding a suitable sparse set of sites; more
generally, we have the following
\begin{prop}
\label{p_avoid}
\begin{itemize}
\item[(i)] Let $\DD\subset\Z^2_n$ be nonempty
and such that~$E^{\Z^2_n}$ occurs for
every field~$\ell$ which vanishes outside~$\DD$, and let~$\rho_\DD$ be the
largest eigenvalue of the transition matrix of the simple random walk
on~$\Z^2_n$ killed upon leaving~$\DD$. Then
$\IP\big[E^{\Z^2_n}(t)\big]\geq\rho_\DD^t$ for all $t\geq 0$.
\item[(ii)] There exist universal positive constants $b_0,C_6$ such
that, for all $b\in[b_0,\frac{n}{10}]$ and $t\geq 0$,
\begin{equation}
\label{eq_avoid}
 \IP\big[F_b(t)\big]\geq\exp\Big(-C_6\frac{t}{b^2\ln b}\Big).
\end{equation}
\end{itemize}
\end{prop}

\begin{proof}
Let~$P_\DD$ be the restriction of the transition matrix of the walk
to $\DD\times \DD$. Since~$P_\DD$ is symmetric and has nonnegative entries,
it has a nonnegative eigenvector~$h$ with eigenvalue~$\rho_\DD$, which we
normalize so that $\max h=h(z)=1$. Then
$\IP_z[S_0,\ldots,S_t\in \DD]=(P_\DD^t\mathbf{1})(z)
\geq(P_\DD^th)(z)=\rho_\DD^t$; on this event, $\ell_t$ vanishes
outside~$\DD$, so~$E^{\Z^2_n}(t)$ occurs, and~\eqref{start_irrelevant}
implies~(i).

To prove~(ii), let $s=n/\lceil 4n/b\rceil$, and let~$H$ be the set of
sites closest to the points of the square grid
$\{(is,js),0\leq i,j<n/s\}$ of the torus. Then every disk of
radius~$b$ contains a site of~$H$, so $\DD=\Z^2_n\setminus H$ satisfies
the assumption of~(i); also, $|H|\leq 25n^2/b^2$, and the distance
between any two sites of~$H$ is at least~$\frac{b}{6}$
(if~$b_0$ is large enough). Using the variational characterization
of~$1-\rho_\DD$ (as the infimum, over $f\neq 0$ vanishing on~$H$, of the
Dirichlet form of~$f$ divided by $\sum_xf(x)^2$) with the test function
$f(x)=\min\big\{1,\min_{w\in H}\ln(1+\|x-w\|)/\ln(1+\frac{b}{20})\big\}$,
it is elementary to obtain that
$1-\rho_\DD\leq C|H|/(n^2\ln b)\leq C'/(b^2\ln b)$,
and~(ii) follows from~(i).
\end{proof}

Together with Theorem~\ref{t_torus_upper}, this gives the following
result for $b=n^\beta$; recall from Theorem~2.3 of~\cite{CP1} that,
with $2\theta\ln^2 r$ independent excursions, where $\theta\in(0,1)$,
the radius of the largest covered disk in~$\B(r)$ is
$r^{(1+\sqrt{\theta})/2+o(1)}$ with high probability; so, at
time~$t_n(2\theta\ln^2 n)$, the event~$F_{n^\beta}$ should be atypical
if $\sqrt{\theta}>2\beta-1$ (this indeed follows from
Corollary~\ref{c_no_cov_disk}).
\begin{cor}
\label{c_no_cov_disk}
Let $\beta\in(0,1)$ and $\theta>0$ be such that
$\sqrt{\theta}>2\beta-1$, and abbreviate
$\omega_\beta=\min\{1+\sqrt{\theta}-2\beta,\,1-\beta\}$. Then
\begin{equation}
\label{eq_no_cov_disk}
 \exp\big(-n^{2(1-\beta)+o(1)}\big)
 \leq\IP\big[F_{n^\beta}\big(t_n(2\theta\ln^2 n)\big)\big]
 \leq\exp\big(-n^{2\omega_\beta-o(1)}\big).
\end{equation}
In particular, if $\theta\geq\beta^2$, then the probability
in~\eqref{eq_no_cov_disk} is $\exp\big(-n^{2(1-\beta)+o(1)}\big)$.
\end{cor}

\begin{proof}
The lower bound follows from Proposition~\ref{p_avoid}~(ii), since
$t_n(2\theta\ln^2 n)\leq Cn^2\ln^2 n$.

For the upper bound, fix
$y\in(0,\omega_\beta)$ and a small $\eta>0$, and use
Theorem~\ref{t_torus_upper} (for decreasing events) with
$\delta=\frac{1}{2}$,
$k=\frac{2\theta}{1+\eta}\ln^2 n$, $g=\eta k$ (so that
$k+g=2\theta\ln^2 n$), and $m=\lfloor n^y\rfloor$; then
$r_m=n^{1-y+o(1)}$, and $r_m>n^{\beta}$ since $y<1-\beta$.
By monotonicity, it is enough to show that $N=2\theta_1\ln^2 n$
independent excursions, where $\theta_1=\frac{\theta}{1+\eta}$, make
the event~$E^{\B(r_m)}$ fail with high probability.

Note that $N=2\theta_2\ln^2 r_m$, where
$\theta_2=\theta_1(1-y)^{-2}(1+o(1))$. If $\theta_1>(1-y)^2$,
then, by~\eqref{eq_cov_excursions} and monotonicity, $\B(r_m)$ is
covered with high probability, and so is any disk of radius~$n^\beta$
inside it. Otherwise, by Theorem~2.3 of~\cite{CP1} (used with
a fixed $\theta_3\in(0,1)$ slightly smaller than $\theta_1(1-y)^{-2}$,
together with monotonicity), with high probability~$\B(r_m)$ contains
a covered disk of radius~$n^{\beta'}$ with any fixed
$\beta'<\min\{\frac{1}{2}(1-y+\sqrt{\theta_1}),1-y\}$, and this minimum
is larger than~$\beta$ if~$\eta$ is small enough, since $y<\omega_\beta$.
Note that, if $\theta>\beta^2$, then (for small enough~$\eta$) one can
choose~$y$ arbitrarily close to $1-\beta=\omega_\beta$ in such a way
that $\theta_1>(1-y)^2$; so, in this case, only the first possibility
has to be considered, and the upper bound in~\eqref{eq_no_cov_disk}
does not rely on Theorem~2.3 of~\cite{CP1}.

In both cases, $\psi\to 0$ as $n\to\infty$ (the second term in the
definition of~$\psi$ is at most $C_1e^{-c\ln^2 n/\ln\ln n}$), and
so~\eqref{eq_torus_upper} implies that
\[
\IP\big[F_{n^\beta}(t_n(2\theta\ln^2 n))\big]\leq
C_1\exp\Big(-\frac{c_1\eta}{2}m^2\ln\frac{1}{\psi}\Big)
\leq\exp(-n^{2y})
\]
for all large enough~$n$. Since $y<\omega_\beta$ is
arbitrary, this proves the upper bound in~\eqref{eq_no_cov_disk}.
\end{proof}
When $(2\beta-1)^+<\sqrt{\theta}<\beta$, the bounds
in~\eqref{eq_no_cov_disk} do not match; we expect that the upper bound is
sharp there (by the freezing heuristic after Corollary~\ref{c_max_LT}),
i.e., that the exponent is $2(1+\sqrt{\theta}-2\beta)$, which grows
linearly in~$\sqrt{\theta}$ up to its saturation value $2(1-\beta)$ at
$\sqrt{\theta}=\beta$.

\begin{rem}
\label{r_no_plateau_exc}
The saturation in Corollary~\ref{c_no_cov_disk} has no counterpart for
independent excursions. Indeed, by~\eqref{eq_submult} (and monotonicity),
$j\mapsto-\ln\IP_n^{(j)}[E^{\B(n)}]$ is superadditive for decreasing
events; so, for $\beta\in(\frac{1}{2},1)$, Corollary~2.4 of~\cite{CP1}
(used with $a=\beta$ and $\delta=\frac{1}{2}$) implies that, with
$2\theta\ln^2 n$ independent excursions, the probability that~$\B(n)$
contains no covered disk of radius~$n^\beta$ is at most
$\exp(-c\theta\ln^2 n)$ for all $\theta\geq 2(2\beta-1)^2$ and all large
enough~$n$, where $c>0$ only depends on~$\beta$.
On the other hand, for all $\beta\in(0,1)$ and $\theta>0$, this
probability is at least $\exp\big(-2(1-\beta+o(1))\theta\ln^3 n\big)$.
Indeed, let $d=\lfloor n^\beta\rfloor-2$. By Lemma~3.11 of~\cite{P21}
(cf.~\eqref{exit_annulus}), for all large enough~$n$, an excursion started
at any $y\in\partial\B(n)$ hits~$\partial\B(en)$ before entering~$\B(n-d)$
with probability at least~$\frac{d}{4n}$; if all the $2\theta\ln^2 n$
excursions do so, then $\ell=0$ on~$\B(n-d)$. Since
$\B(x,n^\beta)\subset\B(n)$ implies that $\|x\|\leq n-n^\beta+2\leq n-d$,
there is then no covered disk of radius~$n^\beta$
in~$\B(n)$, and the probability of this is at least
$\big(\frac{d}{4n}\big)^{2\theta\ln^2 n}$.
On the torus, the probability of a decreasing global event is also
submultiplicative in time: by the Markov property
and~\eqref{start_irrelevant},
\[
 \IP\big[E^{\Z^2_n}(t+s+1)\big]
 \leq\IP\big[E^{\Z^2_n}(t)\big]\,\IP\big[E^{\Z^2_n}(s)\big]
 \qquad\text{for all }t,s\geq 0.
\]
Together with Corollary~\ref{c_no_cov_disk} and~\eqref{eq_avoid}, this
implies that, for any fixed $\theta_0\geq\beta^2$,
\[
 -\ln\IP\big[F_{n^\beta}(t)\big]=t\,n^{-2\beta+o(1)}
 \qquad\text{uniformly in }t\geq t_n(2\theta_0\ln^2 n).
\]
That is, in this regime the cost per unit of time is, to the leading
order, the same as for avoiding the set~$H$ from the proof of
Proposition~\ref{p_avoid}. In particular, for fixed $\theta\geq\beta^2$,
the value of~$\theta$ only affects the factor~$n^{o(1)}$
in~\eqref{eq_no_cov_disk}, while, e.g., for~$t$ of order
$n^{2+\alpha}\ln^2 n$ with fixed $\alpha>0$, the above display gives
$-\ln\IP[F_{n^\beta}(t)]=n^{2(1-\beta)+\alpha+o(1)}$.
\end{rem}

Finally, for decreasing global events (such as
``the maximal local time does not exceed a given level'' or
``there is no covered disk of a given radius'',
see Sections~2.2 and~2.3 of~\cite{CP1}; note that these events are
local in the sense of Definition~\ref{df_local}), Theorem~\ref{t_torus_fails}
shows that the probabilities that the event atypically fails to occur
on the torus (i.e., that the maximal local time is too large,
or that there is a covered disk which is too large) can be
estimated in the same way as in Corollaries~2.5 and~2.6
of~\cite{CP1}.

\section{Preliminaries}
\label{s_prelim}

\subsection{Excursions and soft local times}
\label{s_exc_process}
We keep the notation of Section~3 of~\cite{CP1}. In particular,
for a set~$A$,
\[
 \tau_A = \min\{k\geq 0: S_k\in A\},
 \qquad
 \tau^+_A = \min\{k\geq 1: S_k\in A\}
\]
are the entrance and the hitting times of~$A$, and, for $A\subset A'$
such that $A\cap\partial A'=\emptyset$, the excursions
of the walk between~$A$ and~$\partial A'$ are defined by means of
the stopping times
\[
 J_0 = \tau_A, \quad
 D_i = \min\{t> J_i : S_t \in \partial A'\}, \quad
 J_{i+1} = \min\{t> D_{i} : S_t \in A\}, \quad i\geq 0:
\]
the $i$th excursion is $(S_{J_i},\ldots,S_{D_i})$
(note that $S_{J_i}\in\partial A$ for all $i\geq 1$, and also for $i=0$
when $S_0\notin A\setminus\partial A$).
We say that an excursion is \emph{started by time~$t$} if $J_i\leq t$.
As before, the excursions between~$\B(x,r)$ and~$\partial\B(x,R)$
are also called $r\to R$ excursions when the centre is clear
from the context. The relative harmonic measure is
\[
 \hm_A^{A'}(y) = \frac{\IP_y[\tau^+_{\partial A'}<\tau^+_A]}
 {\sum_{z\in\partial A}\IP_z[\tau^+_{\partial A'}<\tau^+_A]},
 \qquad y\in\partial A,
\]
and~$\IP_r^{(N)}$ refers to~$N$ independent
$r\to er$ excursions started from~$\hm_{\B(r)}^{\B(er)}$,
i.e., simple random walk paths with this initial law,
stopped upon hitting~$\partial\B(er)$. More generally, for $R>r+1$,
we denote by~$\IP_{r,R}^{(N)}$ the law of the field of local times
on~$\B(r)$ generated by~$N$ independent $r\to R$ excursions started
from~$\hm_{\B(r)}^{\B(R)}$; so, $\IP_r^{(N)}=\IP_{r,er}^{(N)}$.

To compare the excursions of the walk on the torus with
independent ones, we use the method of soft local times~\cite{SLT}
in the form of Section~3.3 of~\cite{CP1}. Besides the construction
itself, which is used in Section~\ref{s_decoupling} below, we need
the following consequence of Corollary~3.10 of~\cite{CP1} (used there
with $R=er$, for the simple random walk on the torus, and with only
one pair of nested disks).
\begin{prop}
\label{p_SLT}
There exist positive constants $C_7,C_8,c_5,r_0$ such that
the following holds for all $r\geq r_0$ with $er<n/3$,
all $x\in\Z^2_n$, and all $y\notin\B(x,er)\setminus\partial\B(x,er)$.
One can construct on a common probability space
the simple random walk on~$\Z^2_n$ started at~$y$,
with its successive excursions $Z^{(1)},Z^{(2)},\ldots$
between~$\B(x,r)$ and~$\partial\B(x,er)$,
and a sequence $\tZ^{(1)},\tZ^{(2)},\ldots$ of independent
excursions between~$\B(x,r)$ and~$\partial\B(x,er)$ with
initial law~$\hm_{\B(x,r)}^{\B(x,er)}$, in such a way that,
for all $j\geq 1$ and $v\in\big[C_7\sqrt{j},j\big]$,
\begin{equation}
\label{eq_SLT}
\IP\Big[\big\{\tZ^{(1)},\ldots,\tZ^{(\lfloor j-v\rfloor)}\big\}
 \subset\big\{Z^{(1)},\ldots,Z^{(j)}\big\}
 \subset\big\{\tZ^{(1)},\ldots,\tZ^{(\lceil j+v\rceil)}\big\}\Big]
 \geq 1-C_8e^{-c_5v^2/j}.
\end{equation}
\end{prop}
Note that, if $S_0=y\notin\B(x,er)\setminus\partial\B(x,er)$,
then the field of local times on~$\B(x,r)$ at time~$t$ is generated
by the excursions between~$\B(x,r)$ and~$\partial\B(x,er)$ which are
started by time~$t$, with the last of them possibly not completed.

\subsection{Control of the excursion counts}
\label{s_exc_control}
The key technical fact behind Theorem~\ref{t_torus_upper} is that
the \emph{total} number of excursions in a family of pairs of nested
disks which ``fills'' the torus is very well concentrated.

Fix an integer $m\geq 1$, abbreviate $h=n/m$, and
let $x_0\in\R^2/n\Z^2$. Consider the~$m^2$ points
\[
 x_{i,j} = x_0+(ih,jh), \qquad 0\leq i,j<m,
\]
of the continuous torus (we stress that neither~$h$ nor the
coordinates of these points need to be integers; for such points,
$\B(x_{i,j},r)$ is still the set of sites of~$\Z^2_n$ at distance
at most~$r$ from~$x_{i,j}$).
Let $0<a<b<\frac{1}{2}$ be fixed, and abbreviate
\[
 B=\bigcup_{i,j} \B(x_{i,j},ah), \qquad
 B'=\bigcup_{i,j} \B(x_{i,j},bh);
\]
note that the disks $\B(x_{i,j},bh)$ are disjoint
since $b<\frac{1}{2}$.
Let~$\zeta(t)$ be the total number of excursions
between~$B$ and~$\partial B'$ started by time~$t$.
\begin{lem}
\label{l_excurs_control_R/r=e}
There exist positive constants $c,C,h_0$ (depending only
on~$a$ and~$b$) such that, for all $h\geq h_0$,
$\delta\in[Ch^{-1},1]$, $t\geq 1$, and any starting
point of the walk, we have
\begin{equation}
\label{eq_excurs_control_R/r=e}
\IP\Big[(1-\delta)\frac{\pi t}{2h^2\ln\frac{b}{a}}
\leq \zeta(t)\leq
(1+\delta)\frac{\pi t}{2h^2\ln\frac{b}{a}}
\Big]
 \geq 1-C\exp\Big(-\frac{c\delta^2 t}{h^2}\Big).
\end{equation}
\end{lem}

\begin{proof}
Let~$\gf$ be the Green function of the torus~$\R^2/\Z^2$
normalized by $\Delta \gf = 2\pi(\delta_0-1)$
(see e.g.\ Section~2 of~\cite{LW10}, where the
function~$-\frac{1}{2\pi}\gf$ is considered); that is,
$\gf$ is smooth outside the origin, $\Delta \gf=-2\pi$ there, and
$\gf(z)-\ln|z|$ extends to a smooth function in a
neighbourhood of the origin (here and in the sequel,
for $z\in\R^2/\Z^2$ we denote by~$|z|$ its
distance to the origin). Define
\[
 f_0(z) = \gf(z) \text{ for } z\neq 0,
 \qquad
 f_1(z) = \gf(z) - \ln\frac{|z|}{b}
   \text{ for } |z|<\tfrac{1}{2}
\]
(with~$f_1$ extended by continuity to the origin), so that
\begin{equation}
\label{f0_f1_properties}
 \Delta f_0 = \Delta f_1 = -2\pi,
 \qquad
 f_1(z)-f_0(z) =
  \begin{cases}
   \ln\frac{b}{a}, & \text{if } |z|=a,\\
   0, & \text{if } |z|=b.
  \end{cases}
\end{equation}
We will use~$f_0$ only on $\{|z|\geq a/2\}$ and~$f_1$
only on $\{|z|\leq b\}$; on these sets both functions
are bounded together with their derivatives up to order three.

Now, let
\[
 Y_k = h^{-1}(S_k-x_0) \bmod \Z^2;
\]
this is a well-defined process on~$\R^2/\Z^2$ because $n/h=m$
is an integer, and its increments are
$\pm h^{-1}e_1, \pm h^{-1}e_2$ with probabilities~$\frac{1}{4}$.
Observe that $h|Y_k|$ is the distance from~$S_k$ to the
closest of the points~$x_{i,j}$; in particular, $S_k\notin B$
if and only if $|Y_k|>a$, and $S_k\in B'$ if and only if
$|Y_k|\leq b$.
Next, let the stopping times $(J_i,D_i, i\geq 0)$ be defined
as in Section~\ref{s_exc_process} (with~$B$ in place of~$A$
and~$B'$ in place of~$A'$).
Define the \emph{phase}
\[
 I_k = \1{J_i\leq k<D_i \text{ for some }i\geq 0}
\]
(that is, $I_k=1$ if and only if time~$k$ belongs to one of the
excursions between~$B$ and~$\partial B'$, the time of its end excluded),
and let $N_t$ be the number of $i\geq 0$ such that
$0<J_i\leq t$, so that $|N_t-\zeta(t)|\leq 1$.
Observe that on $\{I_k=0\}$ we have $S_k\notin B$ and therefore
$|Y_k|>a$, $|Y_{k+1}|>a-h^{-1}$; on $\{I_k=1\}$ both~$S_k$
and~$S_{k+1}$ belong to the same disk of~$B'$, so that
$|Y_k|\leq b$, $|Y_{k+1}|\leq b$.
Let~$\F_k$ be the sigma-algebra generated by $S_0,\ldots,S_k$,
and define
\[
 U_k = f_{I_k}(Y_{k+1}) - f_{I_k}(Y_k),
 \qquad
 M_t = \sum_{k=0}^{t-1}\big(U_k - \IE(U_k\mid \F_k)\big).
\]
By the above observation and the Taylor expansion with the remainder
of the third order (note that the increments of~$Y$ are symmetric, so the
first-order terms vanish in the conditional expectation),
we obtain from~\eqref{f0_f1_properties} that
\begin{equation}
\label{drift_U_k}
 \IE(U_k\mid \F_k) = \frac{1}{4h^2}\Delta f_{I_k}(Y_k) + O(h^{-3})
  = -\frac{\pi}{2h^2} + O(h^{-3}),
 \qquad
  |U_k| \leq \frac{C}{h},
\end{equation}
so~$M$ is a martingale with increments bounded by~$2Ch^{-1}$.

Now, write
\[
 f_{I_{k+1}}(Y_{k+1}) - f_{I_k}(Y_k)
  = U_k + \big(f_{I_{k+1}}(Y_{k+1}) - f_{I_k}(Y_{k+1})\big).
\]
The last term is nonzero only when the phase changes at
time~$k+1$. If $k+1=J_i$, then $S_{k+1}\in\partial B$,
so $a-h^{-1}<|Y_{k+1}|\leq a$, and that
term equals $-\ln\frac{|Y_{k+1}|}{b}=\ln\frac{b}{a}+O(h^{-1})$;
if $k+1=D_i$, then $S_{k+1}\in\partial B'$,
so $b-h^{-1}<|Y_{k+1}|\leq b$, and
it equals $\ln\frac{|Y_{k+1}|}{b}=O(h^{-1})$.
Since there are~$N_t$ phase changes of the first kind
and at most~$N_t+1$ of the second kind up to time~$t$,
summing the above and using~\eqref{drift_U_k}, we obtain
\begin{equation}
\label{telescope_f}
 f_{I_t}(Y_t) - f_{I_0}(Y_0)
  = M_t - \frac{\pi t}{2h^2} + N_t\ln\frac{b}{a}
    + O\Big(\frac{t}{h^3}+\frac{N_t+1}{h}\Big).
\end{equation}
The left-hand side of~\eqref{telescope_f} is bounded
by a constant, and
$N_t\ln\frac{b}{a}\leq \big|N_t\ln\frac{b}{a}
-\frac{\pi t}{2h^2}\big|+\frac{\pi t}{2h^2}$;
so, for all large enough~$h$,
\begin{equation}
\label{N_t_via_M_t}
 \Big|\zeta(t)-\frac{\pi t}{2h^2\ln\frac{b}{a}}\Big|
  \leq C\Big(|M_t| + 1+\frac{t}{h^3}\Big).
\end{equation}
Since $\IP[|M_t|>v]\leq 2\exp(-cv^2h^2/t)$ by the Azuma-Hoeffding
inequality, \eqref{eq_excurs_control_R/r=e} follows (note that it holds
trivially when $\delta^2t/h^2$ is bounded, and that the last term
in~\eqref{N_t_via_M_t} is at most half of
$\delta\frac{\pi t}{2h^2\ln(b/a)}$ when $\delta h$ and $\delta t/h^2$ are
large enough).
\end{proof}

In Lemma~\ref{l_excurs_control_R/r=e} the radii of the disks
are proportional to~$h$; this, however, permits us to treat
much smaller disks rather easily, since the number of
``smaller'' excursions generated by each ``bigger'' excursion
has an almost explicit law. For $0<r<R$, let~$\zeta^{r,R}(t)$
be the total number of excursions between
$\bigcup_{i,j}\B(x_{i,j},r)$ and
$\bigcup_{i,j}\partial\B(x_{i,j},R)$ started by time~$t$.
\begin{cor}
\label{c_exc_count_R/r}
There exist positive constants $c,C,r_0$ such that,
for all $r\geq r_0$, all~$R$ such that $2r\leq R\leq e^{-3}h$,
$\delta\in[Cr^{-1},1]$, $t\geq 1$, and any starting
point of the walk, we have
\begin{equation}
\label{eq_excurs_control_R/r_any}
\IP\Big[(1-\delta)\frac{\pi t}{2h^2\ln\frac{R}{r}}
\leq \zeta^{r,R}(t)\leq
(1+\delta)\frac{\pi t}{2h^2\ln\frac{R}{r}}
\Big]
 \geq 1-C\exp\Big(-\frac{c\delta^2 t}
 {h^2\ln\frac{h}{r}}\Big).
\end{equation}
\end{cor}

\begin{proof}
We use Lemma~\ref{l_excurs_control_R/r=e} with $a=e^{-2}$,
$b=e^{-1}$, and keep the notations $B$, $B'$, $J_i$, $D_i$
from its proof;
the excursions between~$B$ and~$\partial B'$ are referred to
as \emph{big}, and those counted by~$\zeta^{r,R}$
as \emph{small}. Observe that the walk cannot enter
a disk of radius~$R$ outside the time intervals $[J_i,D_i]$,
so each small excursion is contained in one of these intervals.
Let~$\eta_i$ be the number of small excursions
contained in $[J_i,D_i]$, $i\geq 0$.
Abbreviate
\[
 \Lambda = \ln\frac{h}{er}, \qquad
 \mu = \Big(\ln\frac{R}{r}\Big)^{-1},
\]
and note that $\Lambda\geq 2$ and $\mu \Lambda>1$.

Let~$x$ be one of the centres~$x_{i,j}$, and $R_1>r$.
For any site~$y$ such that $r<\|y-x\|\leq R_1$ we have
\begin{equation}
\label{exit_annulus}
 \IP_y\big[\tau_{\partial\B(x,R_1)}<\tau_{\B(x,r)}\big]
  = \frac{\ln\frac{\|y-x\|}{r}+O(r^{-1})}{\ln\frac{R_1}{r}+O(r^{-1})}
\end{equation}
(this follows from the optional stopping theorem applied
to the potential kernel, as in e.g.\ Lemma~3.11 of~\cite{P21};
the fact that~$x$ need not be a lattice site
only affects the $O(\cdot)$-terms).
Now, for $z\in\partial\B(x,e^{-2}h)$, denote by~$\eta$
the number of small excursions of the walk started at~$z$
before it hits~$\partial\B(x,e^{-1}h)$.
Using~\eqref{exit_annulus} with $R_1=e^{-1}h$, we obtain
that the walk started at~$z$ enters~$\B(x,r)$ before
hitting~$\partial\B(x,e^{-1}h)$ with probability
$\Lambda^{-1}(1+O(r^{-1}))$, and that the walk started at any site
of~$\partial\B(x,R)$ hits~$\partial\B(x,e^{-1}h)$ before
entering~$\B(x,r)$ with probability
$(\mu \Lambda)^{-1}(1+O(r^{-1}))$.
Therefore, with
$p_{\pm}=\Lambda^{-1}(1\pm Cr^{-1})$, $q_-=(\mu \Lambda)^{-1}(1-Cr^{-1})$,
and $q_+=\min\big\{1,(\mu \Lambda)^{-1}(1+Cr^{-1})\big\}$,
we have for all $k\geq 1$
\begin{equation}
\label{eta_almost_geom}
 p_-(1-q_+)^{k-1} \leq \IP_z[\eta\geq k] \leq p_+(1-q_-)^{k-1};
\end{equation}
that is, $\eta$ is ``almost'' a product of two independent
random variables, Bernoulli with parameter~$\Lambda^{-1}$
and Geometric with parameter~$(\mu \Lambda)^{-1}$, so that
its expectation is close to~$\mu$ and its variance
is of order~$\mu^2\Lambda$.
It is elementary to obtain from~\eqref{eta_almost_geom} that,
for all $\lambda\in\big(0,(8\mu \Lambda)^{-1}\big]$,
\begin{align}
 \IE_z e^{\lambda\eta} &\leq
 \exp\big(\lambda\mu(1+C'r^{-1})+C'\lambda^2\mu^2\Lambda\big),
\label{eta_genmom_upper}\\
 \IE_z e^{-\lambda\eta} &\leq
 \exp\big(-\lambda\mu(1-C'r^{-1})+C'\lambda^2\mu^2\Lambda\big),
\label{eta_genmom_lower}
\end{align}
uniformly in~$z$ and in the choice of the centre~$x$.
The random variables~$\eta_i$ need not be independent; however, by the
strong Markov property at time~$J_i$,
\eqref{eta_genmom_upper}--\eqref{eta_genmom_lower} hold for the
conditional expectations $\IE(e^{\pm\lambda\eta_i}\mid \F_{J_i})$,
$i\geq 1$, so they can be iterated, and the exponential Chebyshev
inequality with $\lambda=c\delta'(\mu \Lambda)^{-1}$
(for a small enough~$c$) implies that,
for all $\delta'\in[2C'r^{-1},1]$ (with~$C'$
from~\eqref{eta_genmom_upper}--\eqref{eta_genmom_lower}) and $k\geq 1$,
\begin{equation}
\label{LD_sum_etas}
 \IP\Big[\Big|\sum_{i=1}^k\eta_i-\mu k\Big|
 >\delta'\mu k\Big]
 \leq 2\exp\Big(-\frac{c'\delta'^2k}{\Lambda}\Big).
\end{equation}
Also, $\IP[\eta_0\geq k]\leq (1-q_-)^{k-1}$ regardless of the starting
point of the walk. Since
\[
 \sum_{i=1}^{\zeta(t)-2}\eta_i \leq \zeta^{r,R}(t)
  \leq \eta_0 + \sum_{i=1}^{\zeta(t)}\eta_i ,
\]
it is then elementary to obtain~\eqref{eq_excurs_control_R/r_any}
from Lemma~\ref{l_excurs_control_R/r=e} (with~$\frac{\delta}{3}$ in place
of~$\delta$) and~\eqref{LD_sum_etas} (with $\delta'=\frac{\delta}{3}$),
recalling that $\Lambda\leq\ln\frac{h}{r}$.
\end{proof}

\begin{rem}
\label{rem_displaced_centres}
Lemma~\ref{l_excurs_control_R/r=e} and
Corollary~\ref{c_exc_count_R/r} remain valid (with constants
depending also on~$\gamma$) if each~$x_{i,j}$ is
substituted by some~$\tilde x_{i,j}$ such that
$\|\tilde x_{i,j}-x_{i,j}\|\leq \gamma$, where~$\gamma>0$ is fixed
(so that, for example, one can have all the centres in~$\Z^2_n$),
and also if the radii of the disks are changed by at most~$\gamma$.
Indeed, it is enough to keep the definition of~$Y$ and to define
the phases with respect to the new sets; then,
the phase changes occur at
$|Y_{k+1}|=a+O(h^{-1})$ and $|Y_{k+1}|=b+O(h^{-1})$,
and the rest of the proof of Lemma~\ref{l_excurs_control_R/r=e}
is unchanged; in the proof of Corollary~\ref{c_exc_count_R/r},
these modifications only affect the $O(\cdot)$-terms.
\end{rem}

Let us single out the case $m=1$ of
Corollary~\ref{c_exc_count_R/r}: for $x\in\Z^2_n$,
$r\geq r_0$, $2r\leq R\leq e^{-3}n$, the number $\zeta^{r,R}_x(t)$
of excursions between~$\B(x,r)$ and~$\partial\B(x,R)$ started by
time~$t$ satisfies, for $\delta\in[Cr^{-1},1]$ and any starting point,
\begin{equation}
\label{eq_count_one_pair}
\IP\Big[\Big|\zeta^{r,R}_x(t)-\frac{\pi t}{2n^2\ln\frac{R}{r}}\Big|
 >\frac{\delta\pi t}{2n^2\ln\frac{R}{r}}\Big]
 \leq C\exp\Big(-\frac{c\delta^2 t}{n^2\ln\frac{n}{r}}\Big).
\end{equation}

As a first application, we compare what happens on one disk
(not necessarily of linear size) at a fixed time to the case of
independent excursions; this is the tool that permits us
to use the results of~\cite{CP1} in the proofs of
Theorems~\ref{t_torus_upper}--\ref{t_torus_fails}.
\begin{lem}
\label{t_one_disk}
There exist universal positive constants $c_6,C_9,r_0$ such that
the following holds for all $x\in\Z^2_n$, $r_0\leq r\leq n/60$,
and $1\leq g\leq u\leq r$. Abbreviate
\[
 \vartheta = C_9\exp\Big(-\frac{c_6g^2}{u\ln\frac{n}{r}}\Big).
\]
\begin{itemize}
\item[(i)] If the events are increasing, then
\begin{equation}
\label{eq_one_disk}
 \IP_r^{(\lfloor u-g\rfloor)}\big[E^{\B(r)}\big]-\vartheta
 \leq \IP_y\big[E^{\B(x,r)}(t_n(u))\big]
 \leq \IP_r^{(\lceil u+g\rceil)}\big[E^{\B(r)}\big]+\vartheta
\end{equation}
for all $y\notin\B(x,er)\setminus\partial\B(x,er)$, and
also with~$\IP$ in place of~$\IP_y$.
\item[(ii)] If the events are decreasing, then the same holds
with $\lfloor u-g\rfloor$ and $\lceil u+g\rceil$ interchanged.
\end{itemize}
\end{lem}

\begin{proof}
We only consider the case of increasing events, since the decreasing
case is completely analogous (with the opposite inequalities and
inclusions).
Let~$K$ be a large constant. If $g<K\sqrt{u}$, then there is nothing
to prove: since $\ln\frac{n}{r}\geq 1$, we have $\vartheta\geq 1$
provided that $C_9\geq e^{c_6K^2}$. So, from now on we assume
that $g\geq K\sqrt{u}$. Until the last paragraph of the proof,
we only assume that $1\leq g\leq u\leq 2r$ (instead of $u\leq r$).
Abbreviate $B=\B(x,r)$, $B'=\B(x,er)$, $t=t_n(u)$,
and let $\zeta(t)=\zeta_x^{r,er}(t)$ be
the number of excursions between~$B$ and~$\partial B'$
started by time~$t$. Since $u-1\leq\frac{\pi t}{2n^2}\leq u$,
by~\eqref{eq_count_one_pair} (used with $R=er$ and
$\delta=\frac{g}{4u}$; note that $\delta\geq\frac{K}{4\sqrt{u}}\geq Cr^{-1}$
because $u\leq 2r$ and $r\geq r_0$) we have, for any starting point,
\begin{equation}
\label{count_in_proof}
 \IP_y\big[|\zeta(t)-u|>\tfrac{g}{3}\big]
 \leq C\exp\Big(-\frac{cg^2}{u\ln\frac{n}{r}}\Big).
\end{equation}

Assume first that $y\notin B'\setminus\partial B'$, and consider
the coupling of Proposition~\ref{p_SLT}. On the event
$\{\zeta(t)\leq u+\frac{g}{3}\}$, the field of local times on~$B$
at time~$t$ is dominated by the one generated by
$Z^{(1)},\ldots,Z^{(j)}$, where $j=\lfloor u+\frac{g}{3}\rfloor$;
on the event in~\eqref{eq_SLT} (with $v=\frac{g}{3}$), the latter
is in turn dominated by the field generated by
$\tZ^{(1)},\ldots,\tZ^{(\lceil u+g\rceil)}$.
Analogously, on $\{\zeta(t)\geq u-\frac{g}{3}\}$ at least
$j'=\lceil u-\frac{g}{3}\rceil-1$ excursions are completed by
time~$t$, and, on the event in~\eqref{eq_SLT}
(with~$j'$ in place of~$j$ and $v=\frac{g}{3}$),
they contain $\tZ^{(1)},\ldots,\tZ^{(\lfloor u-g\rfloor)}$.
Since the events are increasing, \eqref{eq_one_disk} follows
from~\eqref{count_in_proof} and~\eqref{eq_SLT}.

Finally, for the walk started at a uniformly chosen site, let
$\sigma=\tau_{\partial B'}$ and $s=t_n(\frac{g}{4})$; it is elementary
to obtain that $\IP[\sigma>s]\leq\exp\big(-cg/\ln\frac{n}{r}\big)
\leq\exp\big(-cg^2/(u\ln\frac{n}{r})\big)$. The first inequality
in~\eqref{eq_one_disk} for~$\IP$ then follows from the strong Markov
property at time~$\sigma$ and what we have already proved (with
$u-\frac{g}{3}$ and~$\frac{2g}{3}$ in place of~$u$ and~$g$). For the
second one, note that, by stationarity, $\ell_t$ has the same law as the
field generated by $S_{s},\ldots,S_{s+t}$, which, on $\{\sigma\leq s\}$,
is dominated by the field generated by $(S_{\sigma+j},j\geq 0)$ up to
time $t_n(u+\frac{g}{4})$; then, we proceed in the same way (with
$u+\frac{g}{4}$ and~$\frac{3g}{4}$ in place of~$u$ and~$g$; note that
$u+\frac{g}{4}\leq 2r$).
\end{proof}

\subsection{Decoupling}
\label{s_decoupling}
To decouple the excursions in different well-separated disks, we use
the soft local times in the setup of Section~3.3 of~\cite{CP1}
(case~(b), i.e., the simple random walk on~$\Z^2_n$); the point is that,
when the ratio of the radii of the nested disks is large, the entrance
measure to the inner disk is almost flat.

Let $R'\geq e^3R$, let $x_1,\ldots,x_J\in\Z^2_n$ be
such that the disks $\B(x_v,R')$, $v=1,\ldots,J$, are disjoint
and $R'<n/3$, and abbreviate $B_v=\B(x_v,R)$, $B'_v=\B(x_v,R')$.
For the walk started at
$y\notin\bigcup_v(B'_v\setminus\partial B'_v)$, let
$Z_v^{(1)},Z_v^{(2)},\ldots$ be its successive excursions between~$B_v$
and~$\partial B'_v$.
\begin{lem}
\label{l_decoupling}
There exists a universal constant~$C_{10}$ such that,
with
\[
 \eps=C_{10}\Big(\frac{R}{R'}\ln\frac{R'}{R}+\frac{1}{R}\Big),
\]
the following holds whenever $R\geq r_0$ and $\eps<1$.
One can construct, on a common probability space with the walk,
sequences $(\tZ_v^{(i)},i\geq 1)$ of independent excursions
between~$B_v$ and~$\partial B'_v$ with initial
law~$\hm_{B_v}^{B'_v}$, and integer-valued random variables
$N_{*,v}(K)$, $N^*_v(K)$, $v=1,\ldots,J$, $K\geq 1$, such that
\begin{itemize}
 \item[(i)] for all~$v$ and~$K$,
\begin{equation}
\label{eq_sandwich}
 \big\{\tZ_v^{(1)},\ldots,\tZ_v^{(N_{*,v}(K))}\big\}
 \subset\big\{Z_v^{(1)},\ldots,Z_v^{(K)}\big\}
 \subset\big\{\tZ_v^{(1)},\ldots,\tZ_v^{(N^*_v(K))}\big\};
\end{equation}
 \item[(ii)] the families
 $\big(\tZ_v^{(\cdot)},N_{*,v}(\cdot),N^*_v(\cdot)\big)$,
 $v=1,\ldots,J$, are independent;
 \item[(iii)] for all~$v$ and all $1\leq j\leq K$ such that
 $j\geq C_{10}\eps(K+1)$,
\begin{equation}
\label{eq_sandwich_tails}
 \IP\big[N^*_v(K)>K+j\big]\leq e^{-j},
 \qquad
 \IP\big[N_{*,v}(K)<K-j\big]\leq e^{-j}.
\end{equation}
\end{itemize}
\end{lem}

\begin{proof}
We use the construction of Section~3.3 of~\cite{CP1} with
$\A=\bigcup_vB_v$ and $\A'=\bigcup_vB'_v$ (each of the pairs can be
regarded as the pair of interest there, with $c_*=e^3$); recall that
the excursions of the walk between~$\A$ and~$\partial\A'$ are obtained
from a marked Poisson point process on $\partial\A\times\R_+$,
and, by Proposition~3.6~(iii) of~\cite{CP1}, the excursions chosen
during the first~$s$ steps are exactly the marks of the points lying
below the graph of the soft local time~$G_s$ (the rest of the trajectory
of the walk can then be added, conditionally on the endpoints of the
excursions, by the strong Markov property). Abbreviate
$\mu_v=\hm_{B_v}^{B'_v}$, and let $\psi_v(x)=\sum_{z\in\partial B_v}\phi(x,z)$
(in the notation of~\cite{CP1}). By Lemma~3.8 of~\cite{CP1}
(namely, by the estimate on the entrance measure to the inner disk
when the ratio of the radii is large, together with the comparison
between the harmonic measure and the relative one), if~$C_{10}$
is large enough, then
$(1-\eps)\psi_v(x)\mu_v(z)\leq\phi(x,z)\leq(1+\eps)\psi_v(x)\mu_v(z)$
for all possible previous endpoints~$x$ and all $z\in\partial B_v$, so
\begin{equation}
\label{SLT_flat}
 (1-\eps)M_v(s)\mu_v(z)\leq G_s(z)\leq(1+\eps)M_v(s)\mu_v(z),
 \qquad z\in\partial B_v,\ s\geq 0,
\end{equation}
where $M_v(s)=\sum_{i\leq s}\xi_i\psi_v(Z^{(i-1)}_{\text{end}})$.

Now, to a point $(z,u)$ of the Poisson process with $z\in\partial B_v$
we associate its \emph{level} $u/\mu_v(z)$. The levels of the points
in $\partial B_v\times\R_+$ form a Poisson process~$\Pi_v$ on~$\R_+$
with rate~$1$ (since $\sum_z\mu_v(z)=1$), and the marks of these points,
ordered by their levels, are independent excursions between~$B_v$
and~$\partial B'_v$ with initial law~$\mu_v$; we denote them by
$\tZ_v^{(1)},\tZ_v^{(2)},\ldots$ (this is the free soft local
times construction of Corollary~3.10 of~\cite{CP1}).
Clearly, the processes~$\Pi_v$ together with their marks are independent
for different~$v$. Let $\Gamma_v(i)$ be the $i$th point of~$\Pi_v$,
let $\Pi_v(\lambda)$ be the number of points of~$\Pi_v$ in $[0,\lambda]$,
and abbreviate $p=\frac{2\eps}{1+\eps}$, so that
$1-p=\frac{1-\eps}{1+\eps}$ and $p\leq 2\eps$. Define
\[
 N^*_v(K)=\Pi_v\big((1-p)^{-1}\Gamma_v(K+1)\big),
 \qquad
 N_{*,v}(K)=\Pi_v\big((1-p)\Gamma_v(K)\big);
\]
(ii) is then clear. To prove~(i), let~$s$ be the step at which
the $K$th excursion between~$B_v$ and~$\partial B'_v$ is chosen,
and abbreviate $M=M_v(s)$. By~\eqref{SLT_flat}, all the points
of~$\Pi_v$ with levels at most $(1-\eps)M$ are chosen by step~$s$,
and all the chosen ones have levels at most $(1+\eps)M$. Since
exactly~$K$ of them are chosen, we have
$\Pi_v((1-\eps)M)\leq K\leq\Pi_v((1+\eps)M)$, so
$(1-p)\Gamma_v(K)\leq(1-\eps)M$ and
$(1+\eps)M<(1-p)^{-1}\Gamma_v(K+1)$, and~\eqref{eq_sandwich} follows.

Finally, we prove~(iii). The event
$\{N^*_v(K)>K+j\}$ means that
$\Gamma_v(K+j+1)\leq(1-p)^{-1}\Gamma_v(K+1)$,
i.e., that at least~$j$ of the points $\Gamma_v(1),\ldots,\Gamma_v(K+j)$
lie in $\big[(1-p)\Gamma_v(K+j+1),\Gamma_v(K+j+1)\big]$.
Given $\Gamma_v(K+j+1)$, these points are distributed as the order
statistics of $K+j$ independent random variables, uniform on
$[0,\Gamma_v(K+j+1)]$; so (recall that $j\leq K$ and $j\geq C_{10}\eps K$)
\[
 \IP\big[N^*_v(K)>K+j\big]=\IP\big[\text{Binomial}(K+j,p)\geq j\big]
 \leq\binom{K+j}{j}p^j\leq\Big(\frac{4e\eps K}{j}\Big)^j\leq e^{-j}
\]
if~$C_{10}\geq 4e^2$ (increasing~$C_{10}$ does not affect the above argument).
Analogously, $\{N_{*,v}(K)<K-j\}$ means that at least~$j$ of the points
$\Gamma_v(1),\ldots,\Gamma_v(K-1)$ lie in
$\big[(1-p)\Gamma_v(K),\Gamma_v(K)\big]$, so
$\IP[N_{*,v}(K)<K-j]=\IP[\text{Binomial}(K-1,p)\geq j]
\leq\big(\frac{2e\eps K}{j}\big)^j\leq e^{-j}$.
\end{proof}

Compared to Corollary~3.10 of~\cite{CP1} (which uses the same
independent excursions), the advantages of Lemma~\ref{l_decoupling} are
that, when~$\eps$ is small, the difference between the real and the
independent excursions is of order~$1+\eps K$ (instead of~$\sqrt{K}$),
and that the random indices in~\eqref{eq_sandwich} are independent for
different pairs (while the actual excursion counts of the walk in
different disks are dependent).

The window between~$N_{*,v}(K)$ and~$N^*_v(K)$ in
Lemma~\ref{l_decoupling} is of order~$\eps K$ whatever happens,
since~\eqref{SLT_flat} is a worst-case estimate. Using instead
Lemma~3.9 of~\cite{CP1}, which controls the deviation of the soft local
time on~$\partial B_v$ from a multiple of~$\mu_v$, one can make this
window much smaller when~$K$ is large, at the price that the
sandwich~\eqref{eq_sandwich} then only holds with high probability.
Abbreviate
\[
 \eps_{R,R'}=\frac{R}{R'}\ln\frac{R'}{R}+\frac{1}{R}
\]
(so that the quantity~$\eps$ of Lemma~\ref{l_decoupling} equals
$C_{10}\eps_{R,R'}$).
\begin{lem}
\label{l_decoupling_LD}
There exist universal positive constants $c_7,C_{11}$ such that the
following holds whenever $R\geq r_0$. Let $\theta\in(0,1]$, and,
for $K\geq 1$, let
\[
 s_K=C_{11}\,\eps_{R,R'}\Big(\sqrt{K\big(1+\ln\tfrac{R'}{R}\big)}
  +\theta K\Big).
\]
Then, on a common probability space with the walk, one can construct
sequences $(\tZ_v^{(i)},i\geq 1)$ of independent excursions
between~$B_v$ and~$\partial B'_v$ with initial
law~$\hm_{B_v}^{B'_v}$, integer-valued random variables
$N_{*,v}(K)$ and~$N^*_v(K)$, and events~$G_v(K)$, where
$v=1,\ldots,J$ and $K\geq 1$, such that
\begin{itemize}
 \item[(i)] for all~$v$ and~$K$, \eqref{eq_sandwich} holds on~$G_v(K)$,
 and $\IP\big[G_v(K)^\complement\big]\leq C_{11}e^{-c_7\theta^2K}$;
 \item[(ii)] the families
 $\big(\tZ_v^{(\cdot)},N_{*,v}(\cdot),N^*_v(\cdot)\big)$,
 $v=1,\ldots,J$, are independent;
 \item[(iii)] for all~$v$ and~$K$, the random variable $N^*_v(K)-K-1$
 has the Poisson distribution with mean~$2s_K$, and, for all $j\leq K$
 such that $j\geq C_{11}(1+s_K)$,
\begin{equation}
\label{eq_sandwich_tails_LD}
 \IP\big[N^*_v(K)>K+j\big]\leq e^{-j},
 \qquad
 \IP\big[N_{*,v}(K)<K-j\big]\leq e^{-j}.
\end{equation}
\end{itemize}
\end{lem}
Note that the events $G_v(K)$, $v=1,\ldots,J$, are not claimed to be
independent; in the applications, we use the union bound for them.

\begin{proof}
We use the construction of the proof of Lemma~\ref{l_decoupling}, with
the same Poisson processes~$\Pi_v$ of levels and the same independent
excursions~$\tZ_v^{(i)}$, and let
\[
 N^*_v(K)=\Pi_v\big(\Gamma_v(K+1)+2s_K\big),
 \qquad
 N_{*,v}(K)=\Pi_v\big((\Gamma_v(K)-2s_K)^+\big);
\]
(ii) is then clear. Let~$s$ be the step at which the $K$th excursion
between~$B_v$ and~$\partial B'_v$ is chosen, let $M=M_v(s)$ (this is the
total mass of~$G_s$ on~$\partial B_v$), and let
\[
 G_v(K)=\Big\{\sup_{z\in\partial B_v}\Big|\frac{G_s(z)}{\mu_v(z)}-M\Big|
  <s_K\Big\}.
\]
By Lemma~3.9~(ii) of~\cite{CP1} (applied with~$(B_v,B'_v)$ as the pair of
interest and with $c_*=e^3$; the other pairs form the sets~$\widetilde A$
and~$\widetilde A'$ there), if~$C_{11}$ is large enough and~$c_7$ is small
enough, then $\IP[G_v(K)^\complement]\leq C_{11}e^{-c_7\theta^2K}$.
A point of the Poisson process with level~$\lambda$ which lies
above $z\in\partial B_v$ is chosen by step~$s$ if and only if
$\lambda\leq G_s(z)/\mu_v(z)$; so, on~$G_v(K)$, all the points
of~$\Pi_v$ with levels at most $M-s_K$ are chosen by step~$s$, and all the
chosen ones have levels less than $M+s_K$. Since exactly~$K$ of them are
chosen, we have $\Gamma_v(K)<M+s_K$ and $\Gamma_v(K+1)>M-s_K$; therefore,
the chosen points have levels less than $\Gamma_v(K+1)+2s_K$, and all the
points with levels at most $\Gamma_v(K)-2s_K$ are chosen, which
proves~(i).

To prove~(iii), note that the points of~$\Pi_v$ in
$(\Gamma_v(K+1),\infty)$ form a Poisson process of rate~$1$ on this
interval, so $N^*_v(K)-K-1$ has the Poisson distribution with
mean~$2s_K$. Next, for $j<K$ we have $N_{*,v}(K)<K-j$ if and only if
$\Gamma_v(K-j)>\Gamma_v(K)-2s_K$ (for $j=K$, the event
$\{N_{*,v}(K)<0\}$ is empty); since $\Gamma_v(K)-\Gamma_v(K-j)$ is the
sum of~$j$ independent Exponential($1$) random variables, this means that
\[
 \IP\big[N_{*,v}(K)<K-j\big]=\IP\big[\text{Poisson}(2s_K)\geq j\big]
 =\IP\big[N^*_v(K)>K+j\big].
\]
Both inequalities in~\eqref{eq_sandwich_tails_LD} then follow from the
usual bound $\IP[\text{Poisson}(\lambda)\geq j]\leq(\frac{e\lambda}{j})^j$
if $C_{11}\geq 2e^2$.
\end{proof}

In the proof of Theorem~\ref{t_torus_upper},
Lemma~\ref{l_decoupling} is used
with a large ratio of the radii; so, we need to compare
independent excursions with that ratio to the independent
$r\to er$ excursions considered in~\cite{CP1}. This can be done by
an auxiliary use of the walk on a torus, in the following way.
\begin{lem}
\label{l_ratios}
There exist universal positive constants $c_8,C_{12},\eps_0$ such that the
following holds. Let $\rho\geq e^3$ and $R\geq r_0$ be such that
$\eps:=\rho^{-1}\ln\rho+R^{-1}\leq\eps_0$,
and let~$K,j$ be positive integers
such that $2K\ln\rho\leq R$ and
\[
 C_{12}\big(1+\eps\sqrt{K\ln\rho}\,\big)\leq j\leq\frac{K}{4}.
\]
Then, for any global
collection~$\EE$ of increasing events (recall the notation
$\IP_{r,R}^{(N)}$ from Section~\ref{s_exc_process}),
\begin{equation}
\label{eq_ratios_inc}
 \IP_{R,\rho R}^{(K)}\big[E^{\B(R)}\big]
 \leq \IP_R^{(\lceil(K+3j)\ln\rho\rceil)}\big[E^{\B(R)}\big]
  + C_{12}e^{-c_8j^2/K},
\end{equation}
and, for any global collection~$\EE$ of decreasing events,
\begin{equation}
\label{eq_ratios_dec}
 \IP_{R,\rho R}^{(K)}\big[E^{\B(R)}\big]
 \leq \IP_R^{(\lfloor(K-3j)\ln\rho\rfloor)}\big[E^{\B(R)}\big]
  + C_{12}e^{-c_8j^2/K}.
\end{equation}
\end{lem}

\begin{proof}
We may assume that $C_{12}\geq j_0$ for a large universal constant~$j_0$,
so that $j\geq j_0$. Abbreviate $\Delta=\ln\rho$ and $n'=\lceil e^4\rho R\rceil$,
fix $x\in\Z^2_{n'}$, and consider the simple random walk on~$\Z^2_{n'}$
started at some $z\in\partial\B(x,\rho R)$. By
Lemma~\ref{l_decoupling_LD} (used with $J=1$, $R'=\rho R$,
$\theta=\frac{j}{K}$, and~$n'$ in place of~$n$; we omit the index~$v$),
we can construct, together with the walk, a sequence
$\tZ^{(1)},\tZ^{(2)},\ldots$
of independent excursions between~$\B(x,R)$ and~$\partial\B(x,\rho R)$
with initial law~$\hm_{\B(x,R)}^{\B(x,\rho R)}$, random variables
$N_*(\cdot)$, $N^*(\cdot)$, and events $G(\cdot)$ such that~(i)
and~(iii) of that lemma hold (note that $\eps_{R,\rho R}=\eps$); recall that
$\rho R<\frac{n'}{4}$, so that the field these excursions generate
on~$\B(x,R)$ is described by~$\IP_{R,\rho R}^{(\cdot)}$.
Let~$\zeta(t)$ be the number of the excursions of the walk
between~$\B(x,R)$ and~$\partial\B(x,\rho R)$ started by time~$t$,
let~$L_K$ be the field of local times on~$\B(x,R)$ generated by
$\tZ^{(1)},\ldots,\tZ^{(K)}$, and let $t_\pm=t_{n'}\big((K\pm 2j)\Delta\big)$.
We claim that
\begin{equation}
\label{sandwich_fields}
 \IP_z\big[\ell_{t_-}\leq L_K\leq\ell_{t_+}\text{ on }\B(x,R)\big]
 \geq 1-Ce^{-cj^2/K}.
\end{equation}
Indeed, consider the event
\begin{align*}
 &\big\{\zeta(t_-)\leq K-j,\ N^*(K-j)\leq K,\
 \zeta(t_+)>K+j,\ N_*(K+j)\geq K\big\}\\
 &\qquad\cap G(K-j)\cap G(K+j)
\end{align*}
(the last two events are those of Lemma~\ref{l_decoupling_LD}~(i)).
On this event, all the excursions started by time~$t_-$ are among the
first $K-j$ ones, which are among $\tZ^{(1)},\ldots,\tZ^{(K)}$
by~\eqref{eq_sandwich} (which holds on~$G(K-j)$), so $\ell_{t_-}\leq L_K$
on~$\B(x,R)$; also, the first $K+j$ excursions are completed by
time~$t_+$ and, by~\eqref{eq_sandwich} on~$G(K+j)$, they contain
$\tZ^{(1)},\ldots,\tZ^{(K)}$,
so $L_K\leq\ell_{t_+}$ on~$\B(x,R)$.
Since $j\leq\frac{K}{4}$, the quantities~$s_{K\pm j}$ of
Lemma~\ref{l_decoupling_LD} satisfy
$s_{K\pm j}\leq 2C_{11}\eps(\sqrt{K\Delta}+j)$, so
$C_{11}(1+s_{K\pm j})\leq j$ if~$\eps_0$ is small enough and~$C_{12}$ is
large enough. It is then elementary to obtain
from~\eqref{eq_count_one_pair} (used with $R,\rho R,n'$ in place
of $r,R,n$ and with $\delta=\frac{j}{3K}$; note that
$\ln\frac{n'}{R}\leq 3\Delta$), \eqref{eq_sandwich_tails_LD}, and
Lemma~\ref{l_decoupling_LD}~(i) that each of the six conditions which
define the above event fails with probability at most $Ce^{-cj^2/K}$, which
proves~\eqref{sandwich_fields}.

For the walk on~$\Z^2_{n'}$, we denote by~$E^{\B(x,R)}(t)$ the event
that~$E^{\B(R)}$ occurs for the field $y\mapsto\ell_t(x+y)$,
$y\in\B(R)$ (as on~$\Z^2_n$, this makes sense since $R<\frac{n'}{4}$).
In the case of increasing events, \eqref{sandwich_fields} implies that
\[
\IP_{R,\rho R}^{(K)}\big[E^{\B(R)}\big]\leq
\IP_z\big[E^{\B(x,R)}(t_+)\big]+Ce^{-cj^2/K}, 
\]
and~\eqref{eq_ratios_inc}
follows from Lemma~\ref{t_one_disk}~(i) (whose proof only involves
the event~$E^{\B(r)}$, so that it applies to the walk on~$\Z^2_{n'}$
with this convention), used with $r=R$,
$u=(K+2j)\Delta\leq R$, $g=j\Delta$, and~$n'$ in place of~$n$
(note that $z\notin\B(x,eR)$ and $R\leq n'/60$; the error term there is
at most $Ce^{-cj^2/K}$).
In the case of decreasing events, we use the first inequality
in~\eqref{sandwich_fields} and Lemma~\ref{t_one_disk}~(ii) with
$u=(K-2j)\Delta$ in the same way, and obtain~\eqref{eq_ratios_dec}.
\end{proof}

\section{Proofs of the main results}
\label{s_proofs}

\begin{proof}[Proof of Theorem~\ref{t_torus_upper}.]
Abbreviate $t=t_n(k\mp g)$ (with the sign as in~\eqref{eq_torus_upper}),
$h=n/m$, $\Delta=\ln k$, and let
\[
 R'=e^{-3}h, \qquad R=k^{-1}R'=r_m .
\]
Let $x_1,\ldots,x_{m^2}\in\Z^2_n$ be the sites closest to the points
$(ih,jh)$, $0\leq i,j<m$, and let $B_v=\B(x_v,R)$, $B'_v=\B(x_v,R')$.
We refer to the excursions of the walk between~$B_v$ and~$\partial B'_v$
as \emph{box excursions} (see Figure~\ref{f_boxes}), and denote
by~$\zeta_v(t)$ the number of them started by time~$t$.
\begin{figure}[t]
\begin{center}
\includegraphics[width=0.9\textwidth]{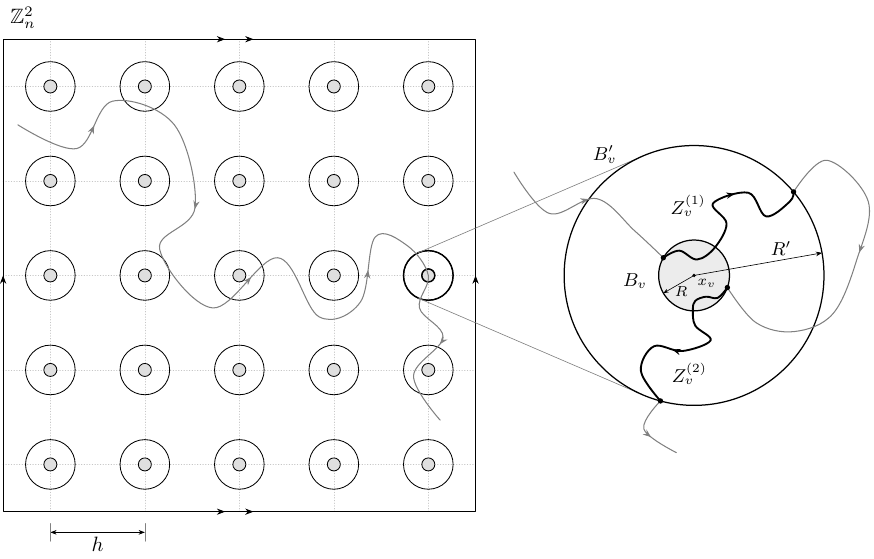}
\caption{The pairs of disks $B_v\subset B'_v$ in the proof of
Theorem~\ref{t_torus_upper} (here $m=5$;
the torus is represented as a square with opposite sides identified),
and a magnified pair with two box excursions (black); the other parts
of the trajectory of the walk are grey. The picture is not to scale:
in fact, $R'=e^{-3}h$ and $R=R'/k$, where~$k$ is large.}
\label{f_boxes}
\end{center}
\end{figure}
We may assume that $C_1\geq 1$, $c_2\leq\frac{1}{2}$, and $c_1\leq e^{-1/2}$;
then, the assumption $\psi\leq(\frac{c_1\delta g}{k})^2$ implies that
$\exp(-\frac{g^2}{k\ln k})\leq c_1^2$, so $g^2\geq k\ln k$.
In particular, if~$k_0$ is large enough, then
$\frac{\delta g}{8\Delta}\geq 4C_{12}$ (we assume that $C_{12}\geq 1$),
and, with~$\eps$ as in Lemma~\ref{l_decoupling} (recall that $R\geq k^2$),
\begin{equation}
\label{eps_small}
 \eps\leq C_{10}\Big(\frac{\ln k}{k}+\frac{1}{k^2}\Big)
 \leq\frac{\delta g}{C'k},
\end{equation}
where~$C'$ is a large universal constant, to be chosen below.
By~\eqref{start_irrelevant}, we may assume that the walk starts
at some $y\notin\bigcup_vB'_v$, so that Lemma~\ref{l_decoupling}
applies to it directly.

We first consider increasing events. Let
\[
 N=\Big\lfloor\frac{k-(1-\frac{\delta}{2})g}{\Delta}\Big\rfloor,
\]
and define the event
\[
 \Lambda_1=\Big\{\sum_{v=1}^{m^2}\zeta_v(t)
  \leq m^2\,\frac{k-(1-\frac{\delta}{4})g}{\Delta}\Big\}
\]
(the total number of box excursions is not too large).
It is elementary to obtain from Corollary~\ref{c_exc_count_R/r}
(using it at time $t_n\big(k-(1-\frac{\delta}{8})g\big)\geq t$
with $\frac{\delta g}{8}\big(k-(1-\frac{\delta}{8})g\big)^{-1}\leq 1$
in place of~$\delta$ there; note that $\sum_v\zeta_v(\cdot)$
is nondecreasing, and that $\ln\frac{h}{R}=3+\ln k\leq 2\ln k$) that
\begin{equation}
\label{est_Lambda_1}
 \IP_y[\Lambda_1^\complement]
  \leq C\exp\Big(-\frac{c\delta^2m^2g^2}{k\ln k}\Big).
\end{equation}
Now, we say that the $v$th box is \emph{low} if $\zeta_v(t)\leq N$.
On~$\Lambda_1$, the number of boxes which are not low is at most
$m^2\big(k-(1-\frac{\delta}{4})g\big)\big(k-(1-\frac{\delta}{2})g\big)^{-1}$,
so there are at least
\[
 m^2\,\frac{\frac{\delta}{4}g}{k-(1-\frac{\delta}{2})g}
 \geq \frac{\delta g}{4k}\,m^2 =: \alpha_0m^2
\]
low boxes.

Next, let~$H_v$ be the event that~$E^{B_v}$ occurs for the field
generated on~$B_v$ by the first~$N$ box excursions around~$x_v$.
If the $v$th box is low, then the
field~$\ell_t$ on~$B_v$ is dominated by that field (the walk visits~$B_v$
only during the box excursions); since the events are increasing and
$E^{\Z^2_n}(t)\subset E^{B_v}(t)$, this means that
$E^{\Z^2_n}(t)\cap\{\text{the $v$th box is low}\}\subset H_v$.
Moreover, by~\eqref{eq_sandwich}, $H_v\subset\tH_v$, where~$\tH_v$ is
the event that~$E^{B_v}$ occurs for the field generated on~$B_v$ by
$\tZ_v^{(1)},\ldots,\tZ_v^{(N^*_v(N))}$; the events~$\tH_v$ are
independent for different~$v$, and, by translation invariance, they
have the same probability $\psi_0:=\IP[\tH_v]$. Therefore, since
on~$\Lambda_1$ there are at least $j_0:=\lceil\alpha_0m^2\rceil$ low
boxes, the union bound implies that
\begin{equation}
\label{union_H_v}
 \IP_y\big[E^{\Z^2_n}(t)\cap\Lambda_1\big]
 \leq \binom{m^2}{j_0}\psi_0^{j_0}
 \leq \Big(\frac{e\psi_0}{\alpha_0}\Big)^{j_0}.
\end{equation}

It remains to estimate~$\psi_0$. Let
$j_1=\lfloor\frac{\delta g}{8\Delta}\rfloor\geq\frac{\delta g}{16\Delta}$,
and note that $N\geq 3j_1$ (since $k-(1-\frac{\delta}{2})g\geq\frac{\delta g}{2}$)
and $N+j_1\leq\frac{2k}{\Delta}$; so, by~\eqref{eps_small}, we have
$j_1\geq 2C_{10}\eps(N+j_1+1)$ if~$C'$ is large enough. Since the events
are increasing, \eqref{eq_sandwich_tails} implies that
\[
 \psi_0\leq\IP\big[N^*_v(N)>N+j_1\big]
   +\IP_{R,R'}^{(N+j_1)}\big[E^{\B(R)}\big]
 \leq e^{-j_1}+\IP_{R,R'}^{(N+j_1)}\big[E^{\B(R)}\big].
\]
Then, we use Lemma~\ref{l_ratios} with $\rho=k$, $K=N+j_1$, and $j=j_1$
(note that $2K\Delta\leq 4k\leq R$ and $j_1\leq\frac{K}{4}$; also,
$\eps_{R,R'}\leq\eps\leq\eps_0$ and
$C_{12}(1+\eps_{R,R'}\sqrt{K\Delta})\leq C_{12}(1+\eps K)\leq j_1$
by~\eqref{eps_small}, if~$C'$ and~$k_0$ are large enough, since
$j_1\geq 2C_{12}$ and $K\geq\Delta$); since
$(K+3j_1)\Delta=(N+4j_1)\Delta\leq k-(1-\delta)g$ and the events are
increasing, we obtain
\[
 \IP_{R,R'}^{(N+j_1)}\big[E^{\B(R)}\big]
 \leq \IP_{r_m}^{(\lceil k-(1-\delta)g\rceil)}\big[E^{\B(r_m)}\big]
  + C_{12}\exp\Big(-\frac{c\delta^2g^2}{k\ln k}\Big).
\]
Since also $e^{-j_1}\leq\exp\big(-\frac{c\delta g}{\ln k}\big)
\leq\exp\big(-\frac{c\delta g^2}{k\ln k}\big)$, with a suitable choice
of the constants~$c_2$ and~$C_1$ we have $\psi_0\leq\psi$. If
$c_1\leq\frac{1}{8e}$, then
$\psi\leq\big(\frac{c_1\delta g}{k}\big)^2\leq
\big(\frac{\alpha_0}{e}\big)^2$, so the right-hand side
of~\eqref{union_H_v} is at most
$\psi^{j_0/2}\leq\psi^{\alpha_0m^2/2}\leq\psi^{\frac{c_1\delta g}{k}m^2}$.
Finally, since $C_1\geq 1$ and $\frac{c_1\delta g}{k}\leq 1$, we have
\[
 \psi^{\frac{c_1\delta g}{k}m^2}
 \geq\exp\Big(-\frac{c_2c_1\delta g^3m^2}{k^2\ln k}\Big)
 \geq\exp\Big(-\frac{c_2m^2g^2}{k\ln k}\Big),
\]
so, if~$c_2$ is small enough, the right-hand side of~\eqref{est_Lambda_1}
is at most $C\psi^{\frac{c_1\delta g}{k}m^2}$. Together
with~\eqref{union_H_v}, this implies~\eqref{eq_torus_upper}.
Note that decreasing~$c_1$ makes the assumption on~$\psi$ more
restrictive and the bound~\eqref{eq_torus_upper} weaker; so, we may
(and do) assume that~$c_1$ is also small enough for the case of
decreasing events, which we consider now.

So, let the events be decreasing. Let~$K_v$ be the number of the box
excursions around~$x_v$ which are completed by time~$t$
(so that $\sum_vK_v\geq\sum_v\zeta_v(t)-m^2$), and let
\[
 N=\Big\lceil\frac{k+(1-\frac{\delta}{2})g}{\Delta}\Big\rceil.
\]
In the same way as in the case of increasing events,
we obtain from Corollary~\ref{c_exc_count_R/r} that the event
\[
 \Lambda'_1=\Big\{\sum_{v=1}^{m^2}\zeta_v(t)
  \geq m^2\,\frac{k+(1-\frac{\delta}{4})g}{\Delta}\Big\}
\]
satisfies
\begin{equation}
\label{est_Lambda_1_dec}
 \IP_y[(\Lambda'_1)^\complement]\leq
 C\exp\Big(-\frac{c\delta^2m^2g^2}{k\ln k}\Big),
\end{equation}
and that, on~$\Lambda'_1$,
\begin{equation}
\label{excess_dec}
 \sum_{v=1}^{m^2}(K_v-N)^+\geq m^2\Big(\frac{\delta g}{4\Delta}-3\Big)
 \geq \frac{\delta g}{8\Delta}\,m^2=:X.
\end{equation}

The numbers~$K_v$ are dependent, but they can be dominated by
independent random variables in the following way. For
$v=1,\ldots,m^2$ and $K\in\Z_+$, let~$Q_v(K)$ be the
event that~$E^{B_v}$ occurs for the field generated on~$B_v$ by
$\tZ_v^{(1)},\ldots,\tZ_v^{(N_{*,v}(K))}$ (with $N_{*,v}(0):=0$), and
let $\widehat K_v=\sup\{K\geq 0: Q_v(K)\text{ occurs}\}$ (with
$\sup\emptyset:=-\infty$). Since~$N_{*,v}(\cdot)$ is nondecreasing and
the events are decreasing, we have $Q_v(K+1)\subset Q_v(K)$ for
all~$K$, so $\{\widehat K_v\geq K\}=Q_v(K)$. Next, the walk visits~$B_v$ only
during the box excursions, so the field~$\ell_t$ on~$B_v$ dominates the
field generated by the first~$K_v$ box excursions, which, in its turn,
dominates the field generated by
$\tZ_v^{(1)},\ldots,\tZ_v^{(N_{*,v}(K_v))}$, by~\eqref{eq_sandwich}.
Since $E^{\Z^2_n}(t)\subset E^{B_v}(t)$ and the events are decreasing,
this means that $Q_v(K_v)$ occurs, i.e., $K_v\leq\widehat K_v$, for all~$v$
on~$E^{\Z^2_n}(t)$. Therefore, with $W_v=(\widehat K_v-N)^+$,
\eqref{excess_dec} implies that
\begin{equation}
\label{dec_via_W}
 \IP_y\big[E^{\Z^2_n}(t)\big]\leq\IP_y\big[(\Lambda'_1)^\complement\big]
  +\IP\Big[\sum_{v=1}^{m^2}W_v\geq X\Big],
\end{equation}
and the random variables~$W_v$ are independent by
Lemma~\ref{l_decoupling}~(ii).

Let us estimate the tails of~$W_v$. Let
$j_1=\lfloor\frac{\delta g}{8\Delta}\rfloor$, and abbreviate
$L=\ln\frac{1}{\psi}$; note that
$1\leq L\leq\frac{c_2g^2}{k\ln k}\leq\frac{N}{2}$, by the assumption
on~$\psi$, by its definition, and since $c_2\leq\frac{1}{2}$. As in
the case of increasing events, \eqref{eps_small} implies
that $j_1\geq 2C_{10}\eps(N+1)$ (if~$C'$ is large enough). Since the
events are decreasing, by~\eqref{eq_sandwich_tails} we have
\begin{align*}
 \IP[W_v\geq 1]\leq\IP[Q_v(N)]
 &\leq\IP\big[N_{*,v}(N)<N-j_1\big]
   +\IP_{R,R'}^{(N-j_1)}\big[E^{\B(R)}\big]\\
 &\leq e^{-j_1}+\IP_{R,R'}^{(N-j_1)}\big[E^{\B(R)}\big],
\end{align*}
and Lemma~\ref{l_ratios} (with $\rho=k$, $K=N-j_1$, and $j=j_1$;
its assumptions are checked as in the case of increasing events, and
$(K-3j_1)\Delta=(N-4j_1)\Delta\geq k+(1-\delta)g$) implies
that, for a suitable choice of~$c_2$ and~$C_1$, both
$\IP_{R,R'}^{(N-j_1)}[E^{\B(R)}]$ and $\IP[W_v\geq 1]$ are at
most~$\psi$. Now, let $w\geq N$, and abbreviate $K=N+w$ and
$j=\lfloor\frac{K}{4}\rfloor$ (so that $j\geq C_{10}\eps(K+1)$,
by~\eqref{eps_small}). Then, by~\eqref{eq_sandwich_tails}
and~\eqref{eq_submult} (for $\IP_{R,R'}^{(\cdot)}$),
\[
 \IP[W_v\geq w]=\IP[Q_v(K)]
 \leq\IP\big[N_{*,v}(K)<K-j\big]
   +\IP_{R,R'}^{(K-j)}\big[E^{\B(R)}\big]
 \leq e^{-j}+\psi^{q},
\]
where $q=\lfloor\frac{K-j}{N-j_1}\rfloor\geq\frac{3K}{4N}-1
\geq\frac{w}{2N}$. Since $L\leq\frac{N}{2}$, we also have
$e^{-j}\leq e^{1-K/4}\leq e\,\psi^{w/(2N)}$; so, we obtain that
\begin{equation}
\label{W_tails}
 \IP[W_v\geq w]\leq 4\,\psi^{\max\{1,\frac{w}{2N}\}}
 \qquad\text{for all }w\geq 1.
\end{equation}

Let $\lambda=\frac{L}{4N}$. By~\eqref{W_tails} (consider separately
the terms with $w\leq 2N$ and $w>2N$),
\[
 \IE e^{\lambda W_v}\leq 1+\lambda\sum_{w\geq 1}e^{\lambda w}\IP[W_v\geq w]
 \leq 1+(2L+5)e^{-L/2}\leq\exp\big(7L\psi^{1/2}\big),
\]
and so, by independence and the exponential Chebyshev inequality,
\[
 \IP\Big[\sum_{v=1}^{m^2}W_v\geq X\Big]
 \leq\exp\big(7m^2L\psi^{1/2}-\lambda X\big).
\]
Since $N\Delta\leq 3k$, we have $\lambda X\geq\frac{c'\delta g}{k}m^2L$
with a universal $c'>0$, and, by the assumption on~$\psi$,
$7\psi^{1/2}\leq\frac{7c_1\delta g}{k}$. So, if~$c_1$ is small
enough, the right-hand side of the above display is at most
$\exp(-\frac{c'\delta g}{2k}m^2L)\leq\psi^{\frac{c_1\delta g}{k}m^2}$.

Finally, as in the case of increasing events, if~$c_2$ is
small enough, then $\psi^{\frac{c_1\delta g}{k}m^2}\geq
\exp\big(-\frac{c_2m^2g^2}{k\ln k}\big)$ dominates the right-hand side
of~\eqref{est_Lambda_1_dec}, and~\eqref{dec_via_W}
implies~\eqref{eq_torus_upper}.
\end{proof}

We now refine the proof of Theorem~\ref{t_torus_upper} to obtain
Corollary~\ref{c_CT_lnln}~(ii) for small~$a$ (see
Remark~\ref{r_CT_small_a}).
\begin{prop}
\label{p_CT_small_a}
There exists a universal constant $c_9\in(0,1)$ such that, for any
$a\in(0,1]$, with $H=a\ln\ln n$,
\[
 \IP\big[\T_n\leq t_n(\hk_n^{-H})\big]\leq\exp\big(-\ln^{c_9a}n\big)
\]
for all large enough~$n$ (depending on~$a$).
\end{prop}

\begin{proof}
Abbreviate $L=\ln n$, $u=\hk_n^{-H}=2L^2-(1+a)L\ln L$, and $t=t_n(u)$.
Let $K_0\geq 1$ be a universal constant, to be chosen below, and let
$c_9=(10+K_0)^{-1}$, $\eta=c_9a$, and $M=K_0\eta$, so that
$a=(10+K_0)\eta$ and $\eta\leq\frac{1}{10}$. In the estimates below, $a$
is fixed, and we assume that~$n$ is large enough. Let
\[
 m=\lfloor L^\eta\rfloor,\qquad h=\frac{n}{m},\qquad
 R'=e^{-3}h,\qquad \rho=L^\eta,\qquad R=\frac{R'}{\rho},
\]
and $\Delta=\ln\rho=\eta\ln L$. As in the proof of
Theorem~\ref{t_torus_upper}, let $x_1,\ldots,x_{m^2}\in\Z^2_n$ be the
sites closest to the points $(ih,jh)$, $0\leq i,j<m$, let
$B_v=\B(x_v,R)$ and $B'_v=\B(x_v,R')$, let~$\zeta_v(t)$ be the number of
box excursions (i.e., excursions between~$B_v$ and~$\partial B'_v$)
around~$x_v$ started by time~$t$, and assume (by~\eqref{start_irrelevant})
that the walk starts at some $y\notin\bigcup_vB'_v$.

First, since $\ln R=L-2\eta\ln L+O(1)$, we have
$\hk_R^{-\eta\ln L}=2L^2-(1+9\eta)L\ln L+O(L)$, while
$N_0:=\lceil u+ML\ln L\rceil=2L^2-(1+10\eta)L\ln L+O(1)$. So,
$N_0\leq\hk_R^{-\eta\ln L}$, and~\eqref{eq_cov_excursions} (used with
$\eps=\frac{\eta}{2}$ and $\gamma=1$, together with monotonicity in the
number of excursions) implies that
\begin{equation}
\label{small_a_one_disk}
 \IP_R^{(N_0)}\big[E^{\B(R)}\big]\leq\exp\big(-c\ln^2L\big),
\end{equation}
where $c>0$ depends on~$a$.

Next, as in the proof of Theorem~\ref{t_torus_upper}, let
\[
 N=\Big\lfloor\frac{u+\frac{1}{2}ML\ln L}{\Delta}\Big\rfloor,
 \qquad
 \Lambda_1=\Big\{\sum_{v=1}^{m^2}\zeta_v(t)
  \leq m^2\,\frac{u+\frac{1}{4}ML\ln L}{\Delta}\Big\},
\]
and say that the $v$th box is \emph{low} if $\zeta_v(t)\leq N$.
By Corollary~\ref{c_exc_count_R/r} (used with~$R$ and~$R'$ in place
of~$r$ and~$R$, and with $\frac{ML\ln L}{5u}$ in place of~$\delta$; note
that $\ln\frac{h}{R}=3+\Delta\leq 2\Delta$),
\[
 \IP_y[\Lambda_1^\complement]
 \leq C\exp\Big(-\frac{cM^2m^2L^2\ln^2L}{u\Delta}\Big)
 \leq\exp\big(-2L^\eta\big),
\]
since $m^2\geq\frac{1}{4}L^{2\eta}$. As explained in
Remark~\ref{r_CT_small_a}, we also use~\eqref{eq_count_one_pair} to show
that no box receives very few excursions. Let
\[
 X=L^{1+\eta/2}\ln L,\qquad
 \V=\Big\{v:\zeta_v(t)<\frac{u-X}{\Delta}\Big\}.
\]
By~\eqref{eq_count_one_pair} (used with~$R$ and~$R'$ in place of~$r$
and~$R$, and with $\frac{X}{2u}$ in place of~$\delta$; note that
$\ln\frac{n}{R}=\ln(e^3m\rho)\leq 3\Delta$), we have
$\IP_y[v\in\V]\leq C\exp\big(-\frac{cX^2}{u\Delta}\big)
\leq C\exp\big(-\frac{cL^\eta\ln L}{2\eta}\big)$ for each~$v$; so, by the
union bound,
\[
 \IP_y[\V\neq\emptyset]
 \leq Cm^2\exp\Big(-\frac{cL^\eta\ln L}{2\eta}\Big)
 \leq\exp\big(-2L^\eta\big)
\]
(note that no independence between the boxes is needed here).
We claim that, on $\Lambda_1\cap\{\V=\emptyset\}$, there are at least
$\alpha m^2$ low boxes, where
\[
 \alpha=\frac{ML\ln L}{8X}=\frac{K_0\eta}{8}L^{-\eta/2}.
\]
Indeed, abbreviate $\mu=\frac{u}{\Delta}$ and $w=\frac{ML\ln L}{\Delta}$,
and let~$b$ be the number of low boxes.
Since the boxes which are not low receive at least $N+1>\mu+\frac{w}{2}$
box excursions, and, on $\{\V=\emptyset\}$, the low ones receive at least
$\mu-\frac{X}{\Delta}$ of them, on $\Lambda_1\cap\{\V=\emptyset\}$ we have
\[
 (m^2-b)\Big(\mu+\frac{w}{2}\Big)+b\Big(\mu-\frac{X}{\Delta}\Big)
 \leq\sum_{v=1}^{m^2}\zeta_v(t)\leq m^2\Big(\mu+\frac{w}{4}\Big),
\]
and hence
\[
 b\geq m^2\,\frac{w/4}{w/2+X/\Delta}
 =m^2\,\frac{ML\ln L}{2ML\ln L+4X}\geq\alpha m^2,
\]
since $X\geq\frac{1}{2}ML\ln L$; this proves the claim.

Now, we use Lemma~\ref{l_decoupling_LD} with $J=m^2$ and
$\theta=L^{\eta/2-1}\ln L\leq 1$. As in the proof of
Theorem~\ref{t_torus_upper}, let~$\tH_v$ be the event that~$E^{B_v}$
occurs for the field generated on~$B_v$ by
$\tZ_v^{(1)},\ldots,\tZ_v^{(N^*_v(N))}$; these events are independent
and have the same probability~$\psi_0$, and, since the walk visits~$B_v$
only during the box excursions, \eqref{eq_sandwich} implies that
$\{\T_n\leq t\}\cap\{\text{the $v$th box is low}\}\cap G_v(N)\subset\tH_v$.
Since $N\geq\frac{L^2}{\Delta}$, we have $\theta^2N\geq\frac{1}{\eta}L^\eta\ln L$,
so the probability that~$G_v(N)$ fails for some~$v$ is at most
\[
 C_{11}m^2\exp\Big(-\frac{c_7L^\eta\ln L}{\eta}\Big)\leq\exp\big(-2L^\eta\big).
\]
Therefore, in the same way as in~\eqref{union_H_v}, we obtain that,
with $j_0=\lceil\alpha m^2\rceil$,
\begin{equation}
\label{small_a_split}
 \IP_y\big[\T_n\leq t\big]\leq 3\exp\big(-2L^\eta\big)
 +\Big(\frac{e\psi_0}{\alpha}\Big)^{j_0}.
\end{equation}

It remains to estimate~$\psi_0$. Let
$j_1=\lfloor\frac{ML\ln L}{8\Delta}\rfloor=\lfloor\frac{K_0L}{8}\rfloor$,
and note that
\begin{equation}
\label{small_a_N_j1}
 (N+4j_1)\Delta\leq u+ML\ln L\leq\min\{N_0,2L^2\}.
\end{equation}
Since $\eps_{R,R'}\leq 2\eta L^{-\eta}\ln L$, $\sqrt{N(1+\Delta)}\leq 2L$,
and $\theta N\leq\frac{2}{\eta}L^{1+\eta/2}$, the quantity~$s_N$ of
Lemma~\ref{l_decoupling_LD} satisfies $s_N\leq CL^{1-\eta/2}\ln L$; so
$C_{11}(1+s_N)\leq j_1\leq N$, and~\eqref{eq_sandwich_tails_LD}
implies that
\[
 \psi_0\leq\IP\big[N^*_v(N)>N+j_1\big]
   +\IP_{R,R'}^{(N+j_1)}\big[E^{\B(R)}\big]
 \leq e^{-j_1}+\IP_{R,R'}^{(N+j_1)}\big[E^{\B(R)}\big].
\]
Then, we use Lemma~\ref{l_ratios} with $K=N+j_1$ and $j=j_1$. By
\eqref{small_a_N_j1}, we have $K\Delta\leq 2L^2$, so its assumptions hold:
$\eps_{R,R'}\leq\eps_0$, $2K\Delta\leq R$, $j_1\leq\frac{K}{4}$, and
$C_{12}(1+\eps_{R,R'}\sqrt{K\Delta})\leq C_{12}(1+3\eta L^{1-\eta}\ln L)
\leq j_1$. Also, since $j_1\geq\frac{K_0L}{16}$ and
$K\leq\frac{2L^2}{\Delta}$, we have $\frac{j_1^2}{K}\geq c'K_0^2\eta\ln L$
with a universal constant $c'>0$. Since $(K+3j_1)\Delta=(N+4j_1)\Delta\leq N_0$
by~\eqref{small_a_N_j1}, we obtain from~\eqref{small_a_one_disk} that
\[
 \IP_{R,R'}^{(N+j_1)}\big[E^{\B(R)}\big]
 \leq\IP_R^{(N_0)}\big[E^{\B(R)}\big]+C_{12}e^{-c_8j_1^2/K}
 \leq e^{-c\ln^2L}+C_{12}L^{-c'c_8K_0^2\eta}.
\]
Now, let~$K_0$ be such that $c'c_8K_0^2\geq 4$. Then
$\psi_0\leq 2C_{12}L^{-4\eta}$, so $\psi_0^{1/2}\leq L^{-\eta}\leq\frac{\alpha}{e}$,
and
\[
 \Big(\frac{e\psi_0}{\alpha}\Big)^{j_0}\leq\psi_0^{j_0/2}
 \leq\exp\big(-\eta\,\alpha m^2\ln L\big)
 \leq\exp\big(-2L^\eta\big),
\]
since $\alpha m^2\geq\frac{\alpha}{4}L^{2\eta}$ and
$\alpha=\frac{K_0\eta}{8}L^{-\eta/2}$.
Together with~\eqref{small_a_split} and~\eqref{start_irrelevant}, this
implies that $\IP[\T_n\leq t]\leq 4\exp(-2L^\eta)\leq\exp(-L^\eta)$,
which proves Proposition~\ref{p_CT_small_a}.
\end{proof}

\begin{proof}[Proof of Theorem~\ref{t_torus_lower}.]
Let $M_1=2\lceil n/s\rceil$, and let $z_1,\ldots,z_M\in\Z^2_n$
(where $M=M_1^2\leq 9n^2/s^2$) be the sites closest to the points
of the grid $\{(in/M_1,jn/M_1), 0\leq i,j<M_1\}$, enumerated
row by row, changing the direction on each new row. Since~$M_1$ is even,
this enumeration is cyclic on the torus: $\|z_{j+1}-z_j\|\leq s$
for all~$j$, where $z_{M+1}:=z_1$.
Abbreviate
\[
 B_j=\B(z_j,s),\qquad B'_j=\B(z_j,es),\qquad B''_j=\B(z_j,e^2s).
\]
Since the disks $\B(z_j,\frac{s}{2})$ cover the torus, any
$A\subset\Z^2_n$ of diameter at most~$\frac{s}{2}$ is contained in one
of the disks~$B_j$; as~$\EE$ is $\frac{s}{2}$-local (and global), this
means that
\begin{equation}
\label{torus_via_Bj}
 E^{\Z^2_n}(t)\supset\bigcap_{j=1}^ME^{B_j}(t)
 \qquad\text{for all }t\geq 0.
\end{equation}

Let $t_1=t_n(u-\frac{g}{2})$, and let
$\BB=\big\{j: E^{B_j}(t_1)\text{ does not occur}\big\}$ be the (random)
set of the indices of ``bad'' disks at time~$t_1$.
By the first inequality in~\eqref{eq_one_disk} for~$\IP$ (used with
$u-\frac{g}{2}$ and~$\frac{g}{2}$ in place of~$u$ and~$g$; note that
$\frac{g}{2}\geq 1$), we have $\IP\big[(E^{B_j}(t_1))^\complement\big]\leq\hpsi$
for all~$j$, if~$C_3$ is large enough and~$c_3$ is small enough.
So, $\IE|\BB|\leq M\hpsi$, and
\begin{equation}
\label{few_bad_disks}
 \IP\big[|\BB|\leq 2M\hpsi\big]\geq\frac{1}{2}
\end{equation}
(note that only the expected number of bad disks is used here, so that no
independence between them is needed).
Next, we describe what the walk is required to do after time~$t_1$.
Abbreviate $\mu_j=\hm_{B_j}^{B'_j}$. There exists $q\in(0,1)$ such
that, for all large enough~$s$, all~$j$, all $w\in\partial B'_j$, and
all $w'\in\partial B_j$,
\begin{equation}
\label{return_fresh}
 \IP_w\big[\tau_{B_j}<\tau_{\partial B''_j},S_{\tau_{B_j}}=w'\big]
 \geq q\mu_j(w')
\end{equation}
(this is obtained in the same way as the analogous estimates
in the proof of the lower bound of Theorem~1.1 of~\cite{CP1},
from Lemma~3.11 of~\cite{P21} and the Harnack inequality
together with the comparison of~$\hm_{B_j}$ and~$\hm_{B_j}^{B'_j}$
in Lemma~3.8 of~\cite{CP1}).
So, by~\eqref{return_fresh}, for the walk started at $w\in\partial B'_j$
one can define (using
an additional independent randomization, which only depends on~$w$
and~$S_{\tau_{B_j}}$) an event
$\Gamma_j\subset\{\tau_{B_j}<\tau_{\partial B''_j}\}$, which we call
a \emph{fresh return}, such that
\begin{equation}
\label{fresh_exact}
 \IP_w\big[\Gamma_j,S_{\tau_{B_j}}=w'\big]=q\mu_j(w')
 \qquad\text{for all }w\in\partial B'_j,\ w'\in\partial B_j.
\end{equation}
In particular, $\IP_w[\Gamma_j]=q$ does not depend on~$w$; so,
conditioning on the occurrence of a fresh return does not change the law
of what happened before it, and, given~$\Gamma_j$, the entrance point
$S_{\tau_{B_j}}$ has the law~$\mu_j$ and is independent of the past.

Now, since the disks $\B(z_j,\frac{s}{2})$ cover the torus, we can
relabel the centres cyclically (in an $\F_{t_1}$-measurable way) so that
$\|S_{t_1}-z_1\|\leq\frac{s}{2}$; this does not change the family of
the disks and the set~$\BB$. After time~$t_1$, the walk proceeds
in \emph{stages}, numbered from~$1$ to~$M$; the $j$th stage starts at
a site~$w$ such that $\|w-z_j\|\leq 4s$, and consists of the following:
\begin{itemize}
 \item[(a)] the walk hits~$\partial B'_j$ before~$\partial B''_j$,
 and then makes a fresh return to~$B_j$;
 \item[(b)] if $j\in\BB$, then, with $N=k'_s$, the walk makes~$N$
 excursions between~$B_j$ and~$\partial B'_j$, each of them
 (except the last one) being followed by a fresh return to~$B_j$.
\end{itemize}
Note that at the end of the $j$th stage the walk is in~$B'_j$,
and so within distance~$4s$ from~$z_{j+1}$.
We say that the $j$th stage is successful if all the above happens,
its duration is at most $C's^2$ (if $j\notin\BB$) or $C's^2(1+N)$
(if $j\in\BB$), and, in the latter case, the~$N$ excursions of~(b)
make~$E^{B_j}$ occur. By~\eqref{fresh_exact} and the strong Markov
property, conditionally on what happened before the stage and on
the occurrence of all the fresh returns in it, these~$N$ excursions are
independent, with initial law~$\mu_j$; so, by the definition of~$k'_s$,
they make~$E^{B_j}$ occur with conditional probability at least~$\frac{6}{7}$.
Next, under the same conditioning, the expected duration of the
stage is at most $C''s^2(1+N)$ (indeed, each excursion and each
return segment is bounded by the exit time from~$B''_j$, and each
of the conditioning events has probability~$q$, or at least a positive
constant in the case of the first hitting of~$\partial B'_j$); so,
if~$C'$ is large enough, then, by the Markov inequality, the duration
of the stage exceeds the above bound with conditional probability at
most~$\frac{1}{7}$. We obtain that, conditionally on what happened
before, the $j$th stage is successful with probability at least~$c'$
if $j\notin\BB$, and at least $c'q^N$ if $j\in\BB$.

Assume that all the stages are successful. Then, the total number of
steps made after time~$t_1$ is at most
\[
 C's^2\big(M+|\BB|(1+N)\big) \leq 18C'n^2(1+2\hpsi N)
 \leq t_n(u)-t_1
\]
on $\big\{|\BB|\leq 2M\hpsi\big\}$, provided that $g\geq C_3(1+\hpsi k'_s)$
with a large enough~$C_3$. Moreover, in this case $E^{B_j}(t_n(u))$
occurs for all~$j$: for $j\notin\BB$ because $E^{B_j}(t_1)$ occurs and
the event is increasing, and for $j\in\BB$ because the field of local
times on~$B_j$ at time~$t_n(u)$ dominates the one generated by
the~$N$ excursions of the $j$th stage.
So, by~\eqref{torus_via_Bj}, \eqref{few_bad_disks}, and the
Markov property at time~$t_1$,
\[
 \IP\big[E^{\Z^2_n}(t_n(u))\big]
 \geq \frac{1}{2}\,(c')^{M}q^{2M\hpsi N},
\]
which implies~\eqref{eq_torus_lower} since $M\leq 9n^2/s^2$.
\end{proof}

\begin{proof}[Proof of Theorem~\ref{t_torus_fails}.]
Again, we only consider increasing events.
Since $E^{\Z^2_n}(t)\subset E^{\B(x,n/60)}(t)$,
\eqref{eq_torus_fails_lower} follows from the second inequality
in~\eqref{eq_one_disk} of Lemma~\ref{t_one_disk} (for~$\IP$, with $r=n/60$).
Next, by~\eqref{torus_via_Bj} with $s=\frac{n}{60}$ (recall that~$\EE$
is $\frac{n}{120}$-local), $E^{\Z^2_n}(t)$ contains the intersection
of the events~$E^{\B(z_j,n/60)}(t)$ over at most $9\cdot 60^2$
disks. So, \eqref{eq_torus_fails_upper} follows
from the union bound and the first inequality in~\eqref{eq_one_disk}
(with $r=n/60$).
\end{proof}

\section*{Acknowledgements}
The authors thank Nina Gantert for many 
useful discussions on this subject.
The authors were partially supported by
CMUP, member of LASI, which is financed by national funds
through FCT --- Funda\c{c}\~ao
para a Ci\^encia e a Tecnologia, I.P.,
under the project with reference UID/00144/2025,
\url{https://doi.org/10.54499/UID/00144/2025}.

During the final stage of this work, 
large language models were used for checking 
the validity of the arguments, for writing 
some technical parts in a detailed way, and
generally as writing assistants; however, 
the high-level mathematical ideas
and proof strategies are entirely human-generated.
The authors take full
responsibility for the content of the paper.

\end{document}